\documentclass[12pt,reqno]{amsart}
\usepackage[a4paper,margin=28mm]{geometry}
\usepackage{amsmath,amssymb,amsthm,mathtools,bm}

\usepackage{empheq}
\usepackage{xcolor}

\usepackage[T1]{fontenc}
\usepackage{lmodern,microtype}
\usepackage[colorlinks=true,linkcolor=blue,citecolor=blue,urlcolor=blue]{hyperref}
\allowdisplaybreaks[2]
\numberwithin{equation}{section}
\newtheorem{theorem}{Theorem}[section]
\newtheorem{lemma}[theorem]{Lemma}

\newtheorem{definition}{Definition}[section]

\newtheorem{corollary}[theorem]{Corollary}
\theoremstyle{remark}
\newtheorem{remark}[theorem]{Remark}
\newcommand{\dd}{\,\mathrm dx}
\newcommand{\dt}{\,\mathrm dt}
\newcommand{\Div}{\operatorname{div}}

\newcommand{\esssup}{\operatorname*{ess\,sup}}

\newcommand{\Lu}{\mathcal L}

\title[Blow-Up Criteria for Compressible NSCH System]{Blow-Up Criteria for the Three-Dimensional Compressible Navier-Stokes/Cahn-Hilliard System with Vacuum}

\thanks{$^*$Corresponding author.}

\author[Yinghua Li]{Yinghua Li}
\address[Y. Li]{School of Mathematical Sciences,
	South China Normal University,
	Guangzhou 510631, China}
\email{liyinghua@m.scnu.edu.cn }

\author[Jingxue Yin]{Jingxue Yin}
\address[J. Yin]{School of Mathematical Sciences,
	South China Normal University,
	Guangzhou 510631, China}
\email{yjx@scnu.edu.cn}

\author[Haoran Zheng]{Haoran Zheng$^*$}
\address[H. Zheng]{School of Mathematical Sciences,
	South China Normal University,
	Guangzhou 510631, China}
\email{hrzheng@scnu.edu.cn}
\date{}
\begin{document}
\begingroup
\renewcommand{\thefootnote}{}
\endgroup
\maketitle
\begin{abstract}
	We investigate finite-time blow-up criteria for strong solutions to the three-dimensional compressible Navier-Stokes/Cahn-Hilliard system in a bounded smooth domain, allowing the initial density to vanish.  The main difficulty lies in recovering the phase field regularity needed for continuation, since the phase field equations degenerate at vacuum and the nonlinear capillary stress couples them to the momentum equation. Through refined coupled energy estimates, we recover this regularity from bounds on the fluid variables alone and derive the following three types of blow-up criteria. First, we derive Serrin-type criteria requiring the density-weighted velocity to satisfy the Serrin condition, together with either bounded density or the velocity divergence in $L^1(0,T;L^\infty)$. Consequently,
	we obtain a Beale--Kato--Majda-type criterion involving
	only the velocity deformation tensor. Finally, if an additional viscosity assumption is imposed or the initial density is bounded away from vacuum, the Serrin condition can be removed from the above criteria.  
\end{abstract}

\section{Introduction}
In this paper, we consider the following compressible Navier-Stokes/Cahn-Hilliard (NSCH) system:
\begin{align}
	&\rho_t+\Div(\rho u)=0,
	&&\text{in } \Omega\times(0,T), \label{mass}\\
	&\rho(u_t+u\cdot\nabla u)-\Lu u+\nabla p
	=-(\Delta\phi)\nabla\phi,
	&&\text{in } \Omega\times(0,T), \label{momentum}\\
	&\rho(\phi_t+u\cdot\nabla\phi)=\Delta\mu,
	&&\text{in } \Omega\times(0,T), \label{phase}\\
	&\rho\mu=-\Delta\phi+\rho\Psi'(\phi),
	&&\text{in } \Omega\times(0,T). \label{chemical}
\end{align}
where $\Omega\subset\mathbb R^3$ is a bounded smooth domain. The variables  $\rho, u, \phi, \mu$ denote the density, velocity, phase-field variable and chemical potential, respectively.
The pressure satisfies the isentropic law $p=\rho^\gamma$ with $\gamma>1$.
For the Landau potential $\Psi(s)=\frac14(s^2-1)^2$, $s\in\mathbb{R}$,
we set $F(\phi):=\Psi'(\phi)=\phi^3-\phi.$
The Lam\'{e} operator $\mathcal{L}$ is defined by
$$
\mathcal{L} u=\lambda \Delta u + (\lambda + \eta) \nabla \operatorname{div} u,
$$
where the viscosity coefficients $\lambda$ and $\eta$ satisfy $\lambda>0$ and $2\lambda+3\eta\ge0$.
The system is supplemented by
\begin{equation}\label{boundary}
 u=0,\qquad \partial_n\phi=\partial_n\mu=0
 \quad\hbox{on }\partial\Omega\times(0,T),
\end{equation}
and the initial conditions
\begin{equation}\label{initial}
 (\rho,\rho u,\rho\phi)|_{t=0}
       =(\rho_0,\rho_0u_0,\rho_0\phi_0).
\end{equation}

The NSCH system is a paradigmatic diffuse-interface (or phase-field) model for two-phase flows. Unlike the classical sharp-interface model, it represents the interface as a thin transition layer across which an order parameter varies smoothly between its bulk values. The Cahn-Hilliard equation describes how advection and diffusion change the local composition, while capillary forces couple the evolving phase distribution to the Navier-Stokes equations. This formulation allows large interfacial deformations and topological changes, such as droplet breakup and coalescence, to be captured on a fixed spatial domain without explicitly tracking the interface. The classical incompressible NSCH formulation for binary fluids with
matched densities can be traced back to Model~H in Hohenberg and
Halperin's classification of dynamic critical phenomena~\cite{HH77}.
Subsequent work developed formulations for fluids with non-matching
densities \cite{AGG12,EZAS23}. Analytical results on incompressible
NSCH systems and their variants can be found in
\cite{AGG24,DPGW,GGM16,GMT,GT20,Zhao19} and the references therein.

The compressible NSCH system was first deduced by Lowengrub and Truskinovsky \cite{LT98}. Abels and Feireisl \cite{AF08} subsequently studied a modified version of this system with the same basic structure as \eqref{mass}--\eqref{chemical}. Under suitable constitutive assumptions, they proved global existence of weak solutions for large initial data. This global existence result was later extended to dynamic boundary conditions in \cite{CFMMPP19}. For the compressible system derived in \cite{LT98}, Kotschote and Zacher \cite{KZ13} used maximal-regularity methods to establish local existence and uniqueness of strong solutions with strictly positive initial density. Further results for compressible NSCH systems concern stationary
solutions \cite{LW20,LW22} and convergence to an incompressible
NSCH system in the low Mach number limit \cite{ALN24}.

When vacuum is taken into account, Ding et al.~\cite{DLYZ26} established a global strong solution theory for the one-dimensional compressible NSCH system. For the three-dimensional system considered here, Li, Yin and Zheng \cite{LYZ} proved local existence and uniqueness of strong solutions for initial data that allow vacuum and satisfy suitable compatibility conditions. Their local theory naturally motivates the study of blow-up criteria and finite-time breakdown for such solutions.

To the best of our knowledge, relatively few blow-up criteria are
available for strong solutions of three-dimensional NSCH systems.
For the incompressible system on a periodic domain, Gibbon
et al.~\cite{GPGP16} established a
Beale--Kato--Majda-type criterion, involving both the velocity and the phase field. More recently,
Fang, Nei and Guo \cite{NFG24} obtained a criterion involving only the velocity for the nonhomogeneous incompressible NSCH system. They showed that if the maximal existence time $T^*$ is finite, then
\[
\lim_{T\to T^*}
\|u\|_{L^{4r/(r-6)}(0,T;L^r)}=\infty,
\qquad r>6.
\]
Their result, however, requires the initial density to be bounded away
from zero. 

In this paper, we aim to establish blow-up criteria for strong solutions of the compressible NSCH system \eqref{mass}--\eqref{chemical}, allowing the initial density to vanish. More precisely, we establish three types of blow-up criteria, all formulated exclusively in terms of fluid quantities and are independent of both the phase field 
$\phi$ and the chemical potential $\mu$.
Before stating our main result, we first introduce the notations and conventions used throughout this paper.
For $1 \leq p \leq \infty$ and integer $k \geq 0$, the standard Sobolev spaces are denoted by:
$$
L^p=L^p(\Omega),\quad W^{k, p}=W^{k, p}(\Omega),\quad H^k=W^{k, 2}(\Omega),\quad H_0^1=\left\{u \in H^1:\left.u\right|_{\partial \Omega}=0\right\} .
$$
Vector and matrix norms are understood componentwise. The dual of $H^1$ is denoted by $(H^1)^*$.
The material derivative is $D_t=\partial_t+u\cdot\nabla$ and we denote $\dot{u} := D_t u$. Set
$
m_0:=\int_\Omega\rho_0\dd>0.
$
The strong solutions to the problem \eqref{mass}--\eqref{initial} are defined as:
\begin{definition}
	$(\rho, u, \phi, \mu)$ is called a strong solution to \eqref{mass}--\eqref{initial} in $\Omega\times(0,T)$ if, for some $q \in (3,6)$, it has the following regularity:
	\begin{align}
		&\rho\in L^\infty(0,T;W^{1,q}),\quad
		\rho_t\in L^\infty(0,T;L^2),\label{class-rho}\\
		&u\in L^\infty(0,T;H^2\cap H_0^1)
		\cap L^2(0,T;W^{2,q}),\label{class-u}\\
		&\sqrt\rho\,u_t\in L^\infty(0,T;L^2),\quad
		u_t\in L^2(0,T;H_0^1),\label{class-ut}\\
		&\phi\in L^\infty(0,T;H^3),\quad
		\phi_t\in L^\infty(0,T;H^1),\quad \sqrt{\rho}\phi_t\in L^\infty(0,T;L^2),\label{class-phi}\\
		&\mu\in L^\infty(0,T;H^2),\quad
		\mu_t\in L^2(0,T;H^1).\label{class-mu}
	\end{align}
	Besides, $(\rho, u, \phi, \mu)$ satisfies \eqref{mass}--\eqref{chemical} a.e. in $\Omega\times(0,T)$, the boundary conditions \eqref{boundary}, and the initial
	conditions \eqref{initial} a.e. in $\Omega$.
\end{definition}

Our first result gives the following Serrin-type criteria.
\begin{theorem}\label{main}
	Let $(\rho, u, \phi, \mu)$ be a strong solution to the problem \eqref{mass}--\eqref{initial}, satisfying \eqref{class-rho}--\eqref{class-mu}. The initial data $(\rho_0, u_0, \phi_0, \mu_0)$ satisfy
	\begin{equation}\label{data}
		0\le \rho_0\in W^{1,q},\quad
		u_0\in H^2\cap H_0^1,\quad \phi_0,\mu_0\in H^3,
	\end{equation}
	for some $q \in (3,6)$ and the compatibility conditions
	\begin{align}
		&\Lu u_0-\nabla\rho_0^\gamma-(\Delta\phi_0)\nabla\phi_0
		=\sqrt{\rho_0}\,g_0,\label{compat-u}\\
		&\Delta\mu_0=\rho_0h_0,\qquad
		\int_\Omega\rho_0h_0\dd=0,\label{compat-phase}\\
		&\rho_0\mu_0=-\Delta\phi_0+\rho_0\Psi'(\phi_0),\label{compat-chemical}
	\end{align}
	for some $g_0\in L^2$ and $h_0\in H^1$.
	If $T^*< \infty$ is the maximal existence time of the associated strong solution, then both
	\begin{equation}\label{criterion}
		\lim_{T\to T^*}\left(
		\|\rho\|_{L^\infty(0,T;L^\infty)}
		+\|\sqrt\rho\,u\|_{L^s(0,T;L^r)}\right)=\infty,
	\end{equation}
	and
	\begin{equation}\label{criterion_2}
		\lim_{T\to T^*}\left(
		\|\operatorname{div} u\|_{L^1(0,T;L^\infty)}
		+\|\sqrt\rho\,u\|_{L^s(0,T;L^r)}\right)=\infty,
	\end{equation}
	where the exponents $r$ and $s$ satisfy
	\begin{equation}\label{serrinrange}
		\frac2s+\frac3r\le1,\qquad 3<r\le\infty,
	\end{equation}
\end{theorem}
\begin{remark}
	The local existence and uniqueness of strong solutions with initial data as in Theorem \ref{main} has been obtained in \cite{LYZ}. Hence, the maximal time $T^*$ is well-defined.
\end{remark}

 As a consequence of Theorem~\ref{main}, we obtain the following
Beale--Kato--Majda-type blow-up criterion
in terms of the deformation tensor.
\begin{corollary}\label{cor-deformation}
	Under the conditions of Theorem~\ref{main}, if $T^*<\infty$, then
	\begin{equation}\label{criterion-deformation}
		\lim_{T\to T^*}
		\|\mathcal D(u)\|_{L^1(0,T;L^\infty)}=\infty,
	\end{equation}
	where $\mathcal D(u)$ is the deformation tensor defined by
	\[
	\mathcal D(u)=\frac12\bigl(\nabla u+(\nabla u)^{\mathsf T}\bigr).
	\]
	Consequently,
	\[
	\lim_{T\to T^*} \|\nabla u\|_{L^1(0,T;L^\infty)}=\infty.
	\]
\end{corollary}

Furthermore, if additional assumptions are prescribed, we establish the following criteria.
\begin{corollary}\label{cor-density-divergence}
	Under the conditions of Theorem~\ref{main}, if $T^*<\infty$, then the following
	statements hold.
	\begin{enumerate}
		\item[(i)] If the viscosity coefficients satisfy
		\begin{equation}\label{assumption_visco}
			\eta<(5+2\sqrt{10})\lambda,
		\end{equation}
		then
		\begin{equation}\label{criterion_B1}
			\lim_{T\to T^*}
			\|\operatorname{div}u\|_{L^1(0,T;L^\infty)}
			=\infty
		\end{equation}
		and
		\begin{equation}\label{criterion_B2}
			\lim_{T\to T^*}
			\|\rho\|_{L^\infty(0,T;L^\infty)}
			=\infty.
		\end{equation}
		
		\item[(ii)] If the initial density is away from vacuum, i.e.
		\[
		\inf_{x\in\Omega}\rho_0(x)>0,
		\]
		then \eqref{criterion_B1} holds without the additional
		viscosity condition \eqref{assumption_visco}.
	\end{enumerate}
\end{corollary}

For the three-dimensional compressible NSCH system with vacuum, we establish counterparts of three representative classes of blow-up criteria for the compressible Navier-Stokes equations \cite{HLXdeformation,HLX}. These include Serrin-type criteria, a Beale--Kato--Majda-type criterion based on the velocity deformation tensor, and, under additional assumptions, criteria based on the density upper bound or the velocity divergence. In all three cases, the continuation hypotheses involve only fluid variables, and the phase regularity needed for continuation is recovered from the coupled equations.

However, obtaining these results requires more than simply following the methods for the NS equations. The main difference lies in the fact that the momentum equation \eqref{momentum} contains an additional capillary force
$-(\Delta\phi)\nabla\phi$. Controlling this force requires more phase
regularity than the basic energy inequality provides, while the
continuation hypotheses impose bounds only on fluid quantities. In addition, our viscosity assumption \eqref{assumption_visco} in Corollary~\ref{cor-density-divergence} improves the condition  $\eta<7\lambda$ in \cite{HLX}.

We now briefly explain the main ideas of the proof. The principal difficulty in the proof of Theorem~\ref{main} is to recover the phase
regularity needed for continuation assuming that \eqref{criterion} fails, that is, both $\|\rho\|_{L^\infty(0,T;L^\infty)}$ and $\|\sqrt\rho\,u\|_{L^s(0,T;L^r)}$ remain bounded as $T\to T^*$.
The proof consists of two main parts.

The first part is to
improve the $L^2(0,T^*;L^2)$ bound for $\nabla\mu$ supplied by the basic
dissipation to an $L^\infty(0,T^*;L^2)$ bound. To address this, we follow the idea in \cite{SWZ} to decompose the velocity as
$u=u_P+u_G$, where $\Lu u_P=\nabla p$ with homogeneous Dirichlet boundary data. Combining the estimate for $u_G$
with the phase energy identity yields a corrected energy $\mathcal H(t)$ involving a term
\[
\int_\Omega \rho (u\cdot\nabla\phi)\mu\,\dd.
\]
Moreover, we show that $\mathcal H$ satisfies
 \[
 \mathcal H(t)\asymp
 1+\|\nabla u(t)\|_{L^2}^2+\|\nabla\mu(t)\|_{L^2}^2,
 \qquad
 \int_0^T \mathcal H(t)\, \mathrm dt\le C,
 \qquad 0<T<T^*,
 \]
 with constants independent of $T$. This, together with the weighted
 Serrin bound in \eqref{criterion}, allows us to apply Gronwall's inequality to the differential
 inequality for $\mathcal H$. The resulting uniform-in-time bound for
 $\mathcal H$ therefore yields uniform $L^2$ bounds for both $\nabla u$ and
 $\nabla\mu$ by the above equivalence. This in turn provides the regularity needed to control the capillary terms in the acceleration estimate. We can therefore adapt the argument in \cite{HLX} to obtain uniform bounds for $\rho$
 in $W^{1,q}$ and for $u$ in $H^2$. Neumann elliptic regularity applied to
 \eqref{phase}  and \eqref{chemical}  then yields $\mu\in L^2(0,T^*;H^3)$
 and $\phi\in L^\infty(0,T^*;H^3)$,
 respectively. See Lemmas~\ref{coupledlow}--\ref{phase-preparation} for details.

It remains to obtain $\mu\in L^\infty(0,T^*;H^3)$, as required for continuation. After differentiating
\eqref{phase} and \eqref{chemical} in time, the main difficulty is to control the term involving
$\rho_t(\mu-F(\phi))\phi_{tt}$. To avoid estimating $\phi_{tt}$
directly, we integrate by parts in time and introduce the energy
correction
\[
-\int_\Omega\rho_t(\mu-F(\phi))\phi_t\dd.
\]
The previously established bounds $\rho_{tt} \in L^2(0,T^*;(H^1)^*)$
and $\left(\mu-F(\phi)\right)\in L^2(0,T^*;H^3)$ give a time-integrable
coefficient in the corrected energy inequality. We thus obtain a
uniform $H^1$ bound for $\phi_t$. Together with the spatial bounds
for $u$ and $\phi$, this gives $\dot\phi\in L^\infty(0,T^*;H^1)$.
Neumann elliptic regularity applied to \eqref{phase} then
yields $\mu\in L^\infty(0,T^*;H^3)$,
completing the continuation argument (see Lemma \ref{endpointphase}). The time-differentiated
identities are justified by forward time differences in
Appendix~\ref{app-phase}.

%

The rest of the paper is organized as follows. Section~\ref{prelim} collects some preliminary estimates. Theorem~\ref{main} is proved in Section~\ref{ProofMain1}. The proofs of Corollaries~\ref{cor-deformation} and~\ref{cor-density-divergence} are given in Sections~\ref{ProofDeformation} and~\ref{ProofMain2}, respectively.

\section{Preliminaries}\label{prelim}
In this section, we recall some known facts and elementary inequalities which will be used frequently. We begin with the following weighted Poincar\'e inequalities.
\begin{lemma}\label{weighted}
Suppose $0\le\rho\le K$ and $\int_\Omega\rho\dd=m_0>0$. Then
\begin{align}
 \|f\|_{H^1}&\le C\left(\|\nabla f\|_{L^2}+
                       \left|\int_\Omega\rho f\dd\right|\right),\label{weightedmean}\\
 \|f\|_{H^1}&\le C\left(\|\nabla f\|_{L^2}+
                             \|\sqrt\rho f\|_{L^2}\right),\label{weightednorm}
\end{align}
where $C$ depends only on $K,m_0,\Omega$.
\end{lemma}
\begin{proof}
Let $\bar f=|\Omega|^{-1}\int_\Omega f\dd$. The ordinary Poincar\'e  inequality gives $\|f-\bar f\|_{L^2}\le C\|\nabla f\|_{L^2}$. Since
\[
 m_0\bar f=\int_\Omega\rho f\dd-
                     \int_\Omega\rho(f-\bar f)\dd,
\]
we have
$$
m_0|\bar f|\le\left|\int_\Omega\rho f\dd\right|+K|\Omega|^{1/2}\|f-\bar f\|_{L^2}.
$$
This proves \eqref{weightedmean}. The Cauchy-Schwarz inequality gives
$$\left|\int_\Omega\rho f\dd\right|\le m_0^{1/2}\|\sqrt\rho f\|_{L^2},$$
 and hence \eqref{weightednorm}.
\end{proof}

Next, we recall the following Gagliardo-Nirenberg inequality, see
\cite{Nirenberg1959}.
\begin{lemma}
	Let $\Omega \subset \mathbb{R}^n$ be a measurable, bounded, open and connected domain satisfying the cone condition. Let $1 \leq q \leq+\infty$ be a positive extended real quantity. Let $j$ and $m$ be non-negative integers such that $j<m$. Furthermore, let $1 \leq r \leq+\infty$ be a positive extended real quantity, $p \geq 1$ be real and $\theta \in[0,1]$ such that the relations
	$$
	\frac{1}{p}=\frac{j}{n}+\theta\left(\frac{1}{r}-\frac{m}{n}\right)+\frac{1-\theta}{q}, \quad \frac{j}{m} \leq \theta \leq 1
	$$
	hold. Then,
	\begin{equation}\label{GN_ineq}
		\left\|D^j u\right\|_{L^p} \leq C\left\|D^m u\right\|_{L^r}^\theta\|u\|_{L^q}^{1-\theta}+C\|u\|_{L^\sigma}
	\end{equation}
	where $u \in L^q$ such that $D^m u \in L^r$ and $\sigma$ is arbitrary, with one exceptional case: if $r>1$ and $m-j-\frac{n}{r}$ is a non-negative integer, then the additional assumption $\frac{j}{m} \leq \theta<1$ (notice the strict inequality) is needed.
	In any case, the constant $C>0$ depends on the parameters $j, m, n, q, r, \theta$, on the domain $\Omega$, but not on $u$.
\end{lemma}

Then, we list some regularity results of the following boundary value problem for the Lam\'e operator $\mathcal L$:
\begin{equation}\label{lame}
	\left\{\begin{array}{l}
		\lambda \Delta U+(\lambda+\eta) \nabla \operatorname{div} U=F, \text { in } \Omega, \\
		U(x)=0, \text { on } \partial \Omega .
	\end{array}\right.
\end{equation}
The proof can be found in \cite[Proposition 2.1]{SWZ}.
\begin{lemma}\label{lem_SWZ}
	Let $q \in(1, \infty)$ and $U$ be a solution of \eqref{lame}. There exists a constant $C$ depending only on $\lambda, \eta, q$ and $\Omega$ such that the following estimates hold.
	\begin{itemize}
		\item[(1)] If $F \in L^q $, then
		\begin{equation}\label{lame2}
			\|U\|_{W^{2, q} } \leq C\|F\|_{L^q };
		\end{equation}
			
		\item[(2)] If $F \in W^{-1, q} $ (i.e., $F=\operatorname{div} f$ with $f=\left(f_{i j}\right)_{3 \times 3}, f_{i j} \in L^q $ ), then
		\begin{equation}\label{lamediv}
			\|U\|_{W^{1, q} } \leq C\|f\|_{L^q };
		\end{equation}
		
		\item[(3)] If $F=\operatorname{div} f$ with $f=\left(f_{i j}\right)_{3 \times 3}, f_{i j} \in L^\infty  \cap L^2 $, then
		\begin{equation}\label{lamebmo}
			\|\nabla U\|_{\mathrm{BMO}}\le C(\|f\|_{L^\infty} + \|f\|_{L^2}).
		\end{equation}
	\end{itemize}
\end{lemma}
Here $BMO(\Omega)$ stands for the John-Nirenberg's space of bounded mean oscillation whose norm is defined by
\[
\|f\|_{\mathrm{BMO}}=\|f\|_{L^2}+[f]_{\mathrm{BMO}}
\]
with
$$
[f]_{B M O}=\sup _{x \in \Omega, r \in(0, d)} \frac{1}{\left|\Omega_r(x)\right|} \int_{\Omega_r(x)}\left|f(y)-f_{\Omega_r}(x)\right| \mathrm d y,
$$
and
$$
f_{\Omega_r}(x)=\frac{1}{\left|\Omega_r(x)\right|} \int_{\Omega_r(x)} f(y) \mathrm d y,
$$
where $\Omega_r(x)=B_r(x) \cap \Omega, B_r(x)$ is the ball with center $x$ and radius $r$, and $d$ is the diameter of $\Omega .\left|\Omega_r(x)\right|$ denotes the Lebesgue measure of $\Omega_r(x)$.

Finally, we state the following variant of the Brezis-Wainger's inequality established in \cite{SWZ}.
\begin{lemma}\label{lem_log}
	Let $\Omega$ be a bounded Lipschitz domain in $\mathbb{R}^3$  and $f \in$ $W^{1, q}(\Omega)$ with $q \in(3, \infty)$. There exists a constant $C$ depending only on $q$ and $\Omega$ such that
	\begin{equation*}
		\|f\|_{L^\infty}\le C\left[1+
		\|f\|_{\mathrm{BMO}}\log\bigl(e+\|f\|_{W^{1,q}}\bigr)\right].
	\end{equation*}
\end{lemma}

\section{Proof of Theorem \ref{main}}\label{ProofMain1}
Let $(\rho, u, \phi, \mu)$ be a strong solution to the problem \eqref{mass}--\eqref{initial} as described in Theorem~\ref{main}.
We first focus on the proof of \eqref{criterion}. Suppose, to the contrary, that \eqref{criterion} fails. Then there exists a constant $M>0$ such that
\begin{equation}\label{finite}
	\lim_{T\to T^*} (\|\rho\|_{L^\infty(0,T;L^\infty)}
	+\|\sqrt\rho\,u\|_{L^s(0,T;L^r)})\le M,
	\qquad \frac2s+\frac3r\le1,\quad 3<r\le\infty.
\end{equation}
Throughout the paper, $C$ denotes a positive constant that may change from line to line. Unless otherwise stated, $C$ depends only on $\lambda,\eta,\gamma,\Omega,T^*, M$, the fixed exponents $q,r,s$, and the initial data.

To begin with, we have the following basic energy estimate.
\begin{lemma}\label{lem_basicbound}
	Let $(\rho, u, \phi, \mu)$ be a strong solution to the problem \eqref{mass}--\eqref{initial} as described in Theorem~\ref{main}.
	Then, it holds that for any $0<T<T^*$,
	\begin{equation}\label{basicbounds}
		\operatorname*{ess\,sup}_{0<t<T}\left(\|\sqrt\rho u\|_{L^2}+
		\|\rho\|_{L^{\gamma}}+\|\phi\|_{H^1}\right)
		+
		\int_0^{T}(\|\nabla u\|_{L^2}^2+\|\nabla\mu\|_{L^2}^2)\dt\le C.
	\end{equation}
\end{lemma}
\begin{proof}
	Testing \eqref{momentum} with $u$ and using \eqref{mass} yields
	\begin{align}\label{kinetic}
		\frac {\mathrm d}{\mathrm dt}\int_\Omega\left(\frac12\rho|u|^2+
		\frac{\rho^\gamma}{\gamma-1}\right)\dd
		+\lambda\|\nabla u\|_{L^2}^2+(\lambda+\eta)\|\Div u\|_{L^2}^2
		=-\int_\Omega\Delta\phi\,u\cdot\nabla\phi\dd.
	\end{align}
	Then, multiplying \eqref{phase} with $\mu$ gives
	\[
	\int_\Omega\rho\phi_t\mu\dd
	+\int_\Omega\rho u\cdot\nabla\phi\,\mu\dd
	=-\|\nabla\mu\|_{L^2}^2.
	\]
	By \eqref{chemical}, one derives
	\[
	\int_\Omega\rho\phi_t\mu\dd
	=\frac12\frac {\mathrm d}{\mathrm dt}\|\nabla\phi\|_{L^2}^2
	+\int_\Omega\rho\Psi'(\phi)\phi_t\dd.
	\]
	Note that
	\[
	\frac {\mathrm d}{\mathrm dt}\int_\Omega\rho\Psi(\phi)\dd
	=\int_\Omega\rho\Psi'(\phi)(\phi_t+u\cdot\nabla\phi)\dd.
	\]
	Subtracting these identities leaves the capillary contribution
	$\int_{\Omega}\Delta\phi\,u\cdot\nabla\phi$, which cancels the right-hand side of \eqref{kinetic}. Thus, one has
	\begin{equation}\label{basicenergy}
		\mathcal E(t)+\int_0^t\left(
		\lambda\|\nabla u\|_{L^2}^2+(\lambda+\eta)\|\Div u\|_{L^2}^2
		+\|\nabla\mu\|_{L^2}^2\right)\,\mathrm d\sigma
		=\mathcal E(0),
	\end{equation}
	where
	\begin{equation*}
		\mathcal E(t)=\int_\Omega\left(
		\frac12\rho|u|^2+\frac{\rho^\gamma}{\gamma-1}
		+\frac12|\nabla\phi|^2+\rho\Psi(\phi)\right)\dd.
	\end{equation*}
	Hence,
	\begin{equation}\label{basicenergy1}
	\operatorname*{ess\,sup}_{0<t<T}\left(\|\sqrt\rho u\|_{L^2}+
	\|\rho\|_{L^{\gamma}}+\|\nabla \phi\|_{L^2}\right)
	+
	\int_0^{T}(\|\nabla u\|_{L^2}^2+\|\nabla\mu\|_{L^2}^2)\dt\le C.
	\end{equation}
		
	Besides, the inequality
	$
	|s|^4\le 8\Psi(s)+2,
	$
	together with \eqref{basicenergy}, implies
	\[
	\int_\Omega\rho|\phi|^4\,\mathrm d x
	\le 8\int_\Omega\rho\Psi(\phi)\,\mathrm d x
	+2\int_\Omega\rho\,\mathrm d x
	\le C.
	\]
	By H\"older's inequality, one has
	\[
	\left(\int_\Omega\rho|\phi|\,\mathrm d x\right)^2
	\le
	\left(\int_\Omega\rho\,\mathrm d x\right)^{3/2}
	\left(\int_\Omega\rho|\phi|^4\,\mathrm d x\right)^{1/2}
	\le C.
	\]
	Lemma~\ref{weighted} then gives
	\[
	\operatorname*{ess\,sup}_{0<t<T} \| \phi \|_{L^2} \le C.
	\]
	This, together with \eqref{basicenergy1}, completes the proof.
\end{proof}

Following \cite{SWZ}, we decompose the velocity as
	$u=u_P+u_G$ to isolate the pressure contribution. The pressure component $u_P$ solves the Dirichlet problem:
	\begin{equation}\label{split}
		\left\{\begin{aligned}
			&\lambda\Delta u_P+(\lambda+\eta)\nabla\operatorname{div}u_P
			=\nabla p &&\text{in } \Omega,\\
			&u_P=0 &&\text{on } \partial\Omega.
		\end{aligned}\right.
	\end{equation}
	Since $\nabla p=\operatorname{div}(pI)$, where $I$ is the identity matrix,
	Lemma \ref{lem_SWZ} then allows us to control
	$\nabla u_P$ directly in terms of $p$, which is bounded by the upper
	bound on the density. Besides, subtracting \eqref{split} from the momentum equation \eqref{momentum},
	we obtain the following Dirichlet problem for $u_G$:
	\begin{equation}\label{split1}
		\left\{\begin{aligned}
			&\lambda\Delta u_G+(\lambda+\eta)\nabla\operatorname{div}u_G
			=\rho\dot u+(\Delta\phi)\nabla\phi &&\text{in } \Omega,\\
			&u_G=0 &&\text{on } \partial\Omega.
		\end{aligned}\right.
	\end{equation}

The following lemma gives the first key a priori estimate for the coupled fluid and phase variables.
\begin{lemma}\label{coupledlow}
Under the condition \eqref{finite}, it holds that for any $0<T<T^*$,
\begin{equation}\label{firstfluidbound}
 \operatorname*{ess\,sup}_{0<t<T}\left(\|u\|_{H^1}^2+\|\mu\|_{H^1}^2 + \|\phi\|_{H^2}^2\right)
 +
 \int_0^{T}\left(
       \|\sqrt\rho\dot u\|_{L^2}^2
       +\|u\|_{L^{\infty}}^2+\|\phi_t\|_{H^1}^2\right)dt\le C.
\end{equation}
\end{lemma}
\begin{proof}
	\noindent\textit{Step 1. Energy identities.}  By \eqref{chemical}, the capillary force satisfies
	\begin{equation}\label{phase_simply}
		-(\Delta\phi)\nabla\phi=\rho(\mu-F(\phi))\nabla\phi .
	\end{equation}
	Substituting $u_t=u_{G,t}+u_{P,t}$ into \eqref{split1} gives
	\begin{equation}\label{rem}
		\rho u_{G,t}-\mathcal L u_G
		=\rho(\mu-F(\phi))\nabla\phi-\rho u_{P,t}-\rho u\cdot\nabla u .
	\end{equation}
	Testing \eqref{rem} with $2u_{G,t}$ and integrating by parts, we obtain
	\begin{equation}\label{coupledlowfluidtest}
		\begin{aligned}
			&\frac{\mathrm d}{\mathrm dt}\left(
			\lambda\|\nabla u_G\|_{L^2}^2
			+(\lambda+\eta)\|\Div u_G\|_{L^2}^2\right)
			+2\|\sqrt{\rho}\,u_{G,t}\|_{L^2}^2\\
			&\quad=
			2\int_\Omega \rho (\mu-F(\phi))\nabla\phi \cdot u_{G,t}\dd
			-2\int_\Omega \rho u_{P,t}\cdot u_{G,t}\dd
			-2\int_\Omega \rho(u\cdot\nabla u)\cdot u_{G,t}\dd \\
			&\quad=: I_1 +I_2 +I_3.
		\end{aligned}
	\end{equation}
	
	Next, we test
	\eqref{phase} with $\mu_t$ to yield
	\[
	\frac12\frac{\mathrm d}{\mathrm dt}\|\nabla\mu\|_{L^2}^2
	=-\int_\Omega\rho\phi_t\mu_t\dd
	-\int_\Omega\rho(u\cdot\nabla\phi)\mu_t\dd .
	\]
	For the first integral, we differentiate \eqref{chemical} in time and test the resulting equation with $\phi_t$. This gives
	\[
	\int_\Omega\rho\mu_t\phi_t\dd
	=\|\nabla\phi_t\|_{L^2}^2+\int_\Omega\rho F'(\phi)\phi_t^2\dd
	-\int_\Omega\rho_t(\mu-F(\phi))\phi_t\dd .
	\]
	For the second integral, we have
	\[
	-\int_\Omega\rho(u\cdot\nabla\phi)\mu_t\dd
	=-\frac{\mathrm d}{\mathrm dt}\int_\Omega\rho(u\cdot\nabla\phi)\mu\dd
	+\int_\Omega\partial_t(\rho u\cdot\nabla\phi)\mu\dd .
	\]
	Consequently,
	\begin{equation}\label{Qidentity}
		\begin{aligned}
			&\frac{\mathrm d}{\mathrm dt}\left(\frac12\|\nabla\mu\|_{L^2}^2
			+\int_\Omega\rho u\cdot\nabla\phi \mu\dd\right)
			+\|\nabla\phi_t\|_{L^2}^2\\
			&\quad=\int_\Omega\rho_t(\mu-F(\phi))\phi_t\dd
			-\int_\Omega\rho F'(\phi)\phi_t^2\dd
			+\int_\Omega\partial_t(\rho u\cdot\nabla\phi)\mu\dd\\
			&\quad=:J_1+J_2+J_3 .
		\end{aligned}
	\end{equation}

\smallskip\noindent\textit{Step 2. The corrected energy.}
The time derivatives in \eqref{coupledlowfluidtest} and \eqref{Qidentity} lead us to define
\begin{align}\label{Hdef}
	\mathcal H(t)=
	\lambda\|\nabla u_G\|_{L^2}^2
	+(\lambda+\eta)\|\Div u_G\|_{L^2}^2
	+\frac12\|\nabla\mu\|_{L^2}^2
	+\int_\Omega\rho u\cdot\nabla\phi\,\mu\dd+C_0,
\end{align}
where $C_0$ is a positive constant to be fixed below. In fact, this energy $\mathcal H$ controls $\|\nabla u\|_{L^2}^2+\|\nabla\mu\|_{L^2}^2$. To verify this, we first integrate \eqref{chemical} to obtain
\begin{equation}\label{mumean}
	\int_\Omega\rho\mu\dd=\int_\Omega\rho F(\phi)\dd.
\end{equation}
Since $\phi$ is uniformly bounded in $H^1$, the right-hand side is bounded. The weighted Poincar\'e inequality \eqref{weightedmean} therefore yields
\begin{equation}\label{muH1}
	\|\mu\|_{H^1}\le C(1+\|\nabla\mu\|_{L^2}).
\end{equation}
It follows from the system \eqref{split} for $u_P$, Lemma~\ref{lem_SWZ} and the density upper bound \eqref{finite} that
\begin{equation}\label{pressurebounds}
	\|\nabla u_P\|_{L^k}\le C \| p \|_{L^k} \le C \quad(1<k<\infty),
	\qquad \|u_P\|_{L^{\infty}}\le C.
\end{equation}
The last bound follows by taking $k=6$ and applying Poincaré's inequality and the Sobolev embedding $W^{1,6}\hookrightarrow L^\infty$. In particular,
$$
\|\rho u\|_{L^6} + \|\nabla u \|_{L^2} \le C(1+\|\nabla u_G\|_{L^2}).
$$
Hence, by \eqref{basicbounds}, it holds
\begin{equation*}
	\begin{aligned}
		\left|\int_\Omega\rho u\cdot\nabla\phi\,\mu\dd\right|
		&\le\|\rho u\|_{L^3}\|\nabla\phi\|_{L^2}\|\mu\|_{L^6} \\
		&\le C\|\rho u\|_{L^2}^{1/2}\|\rho u\|_{L^6}^{1/2}\|\mu\|_{L^6} \\
		&\le C(1+\|\nabla u_G\|_{L^2})^{1/2}(1+\|\nabla\mu\|_{L^2}) \\
		&\le\varepsilon\|\nabla\mu\|_{L^2}^2
		+C_\varepsilon(1+\|\nabla u_G\|_{L^2}).
	\end{aligned}
\end{equation*}
Taking $\varepsilon$ sufficiently small, we absorb the remaining
linear term by Young's inequality,
\[
C_\varepsilon\|\nabla u_G\|_{L^2}
\le \frac{\lambda}{2}\|\nabla u_G\|_{L^2}^2+C.
\]
Choosing $C_0$ sufficiently large, the coercivity of the
Lam\'e form and \eqref{pressurebounds} then give
\begin{equation}\label{Hcoercivity}
	c\left(1+\|\nabla u\|_{L^2}^2+\|\nabla\mu\|_{L^2}^2\right)
	\le \mathcal H
	\le C\left(1+\|\nabla u\|_{L^2}^2+\|\nabla\mu\|_{L^2}^2\right).
\end{equation}
By increasing $C_0$ if necessary, we may also assume that $\mathcal H\ge 1$. The upper bound in \eqref{Hcoercivity}, together with the basic energy estimate \eqref{basicbounds}, gives $\int_0^T\mathcal H(t)\,dt\le C$ uniformly for $T<T^*$. To complete the proof, we aim to obtain a uniform bound for $\mathcal H$
by applying Gronwall's inequality.

\smallskip\noindent\textit{Step 3. A differential inequality for $\mathcal H$.}
In this step, we will derive a differential inequality for $\mathcal H$. Recall the definition of  $\mathcal H$ in \eqref{Hdef}. Therefore, we add \eqref{coupledlowfluidtest} and
\eqref{Qidentity}, and estimate the terms $I_i$ and $J_i$, $i=1,2,3$.

We first estimate the capillary term $I_1$ in
\eqref{coupledlowfluidtest}. By Young's inequality, one has
\begin{equation}\label{I_1_1}
	|I_1|
	\le \frac{1}{2}\|\sqrt{\rho}\,u_{G,t}\|_{L^2}^2 + C
	\|\sqrt{\rho}\,(\mu-F(\phi))\nabla\phi\|_{L^2}^2.
\end{equation}
In view of the density upper bound \eqref{finite}, it suffices to
estimate $\mu-F(\phi)$ in $L^6$ and $\nabla\phi$ in $L^3$.
Since $F(\phi)=\phi^3-\phi$, the basic $H^1$ bound for $\phi$ gives
\[
\|F(\phi)\|_{L^2}
\le \|\phi\|_{L^6}^3+\|\phi\|_{L^2}\le C.
\]
Moreover, \eqref{muH1} and \eqref{Hcoercivity} imply
\begin{equation}\label{mu_H1}
\|\mu\|_{H^1}\le C\mathcal H^{1/2}.
\end{equation}
Applying the Neumann elliptic
estimate to \eqref{chemical}, we find
\begin{equation}\label{phiH2}
\|\phi\|_{H^2}
\le C\bigl(\|\rho(\mu-F(\phi))\|_{L^2}+\|\phi\|_{L^2}\bigr)
\le C\mathcal H^{1/2},
\end{equation}
where we have used $\mathcal H\ge1$.
By the Gagliardo-Nirenberg inequality \eqref{GN_ineq} and interpolation
between $L^2$ and $L^6$, we deduce from \eqref{phiH2} that
\begin{equation}\label{phign}
	\begin{aligned}
		\|\phi\|_{L^\infty}+\|\nabla\phi\|_{L^3}
		&\le C\|\phi\|_{L^6}^{1/2}\|\phi\|_{H^2}^{1/2}
		+C\|\phi\|_{L^6}
		+\|\nabla\phi\|_{L^2}^{1/2}\|\nabla\phi\|_{L^6}^{1/2}\\
		&\le C\mathcal H^{1/4}.
	\end{aligned}
\end{equation}
Since $\nabla F(\phi)=(3\phi^2-1)\nabla\phi$, it follows that
\[
\|\nabla F(\phi)\|_{L^2}
\le (1+3\|\phi\|_{L^\infty}^2)\|\nabla\phi\|_{L^2}
\le C\mathcal H^{1/2}.
\]
Together with the $L^2$ bound for $F(\phi)$ and \eqref{mu_H1},
this yields
\begin{equation}\label{Fbound}
	\|F(\phi)\|_{H^1}
	+\|\mu-F(\phi)\|_{H^1}\le C\mathcal H^{1/2}.
\end{equation}
Hence, by H\"older's inequality, \eqref{phign}, and \eqref{Fbound},
\begin{equation}\label{forcegrowth}
	\|(\mu-F(\phi))\nabla\phi\|_{L^2}^2
	\le \|\mu-F(\phi)\|_{L^6}^2\|\nabla\phi\|_{L^3}^2
	\le C\mathcal H^{3/2}.
\end{equation}
Then, it follows from \eqref{finite} and \eqref{I_1_1} that
\[
|I_1|
\le \frac12\|\sqrt{\rho}\,u_{G,t}\|_{L^2}^2
+C\mathcal H^{3/2}.
\]

As for $I_2$, one has
\[
	|I_2| \le \frac12\|\sqrt{\rho}\,u_{G,t}\|_{L^2}^2 + C\|u_{P,t}\|_{L^2}^2.
\]
To estimate $\|u_{P,t}\|_{L^2}$, we differentiate \eqref{split} in time to yield
\[
\mathcal L u_{P,t}=\nabla p_t,
\]
where
\[
p_t=-\Div(pu)-(\gamma-1)p\Div u.
\]
For $\zeta\in L^2(\Omega;\mathbb R^3)$, let
$\mathcal L V=\zeta$ with $V=0$ on $\partial\Omega$.
The Dirichlet estimate \eqref{lame2} gives
$\|V\|_{H^2}\le C\|\zeta\|_{L^2}$. By symmetry of the
Lam\'e operator and integration by parts,
\[
\begin{aligned}
	\int_\Omega u_{P,t}\cdot\zeta\dd
	&=-\int_\Omega p_t\Div V\dd\\
	&=-\int_\Omega pu\cdot\nabla\Div V\dd
	+(\gamma-1)\int_\Omega p\,\Div u\,\Div V\dd .
\end{aligned}
\]
Taking the supremum over $\|\zeta\|_{L^2}\le1$, we obtain from \eqref{Hcoercivity} that
\begin{equation}\label{pressuretime}
	\|u_{P,t}\|_{L^2}
	\le C\bigl(\|pu\|_{L^2}+\|p\Div u\|_{L^2}\bigr)
	\le C\|\nabla u\|_{L^2}
	\le C\mathcal H^{1/2}.
\end{equation}
Consequently,
\[
|I_2|
\le \frac12\|\sqrt{\rho}\,u_{G,t}\|_{L^2}^2+C\mathcal H.
\]

For the convection term $I_3$, Young's inequality gives
\begin{equation}\label{I_3_1}
	|I_3|\le \frac14\|\sqrt{\rho}\,u_{G,t}\|_{L^2}^2
	+4\|\sqrt{\rho}\,u\cdot\nabla u\|_{L^2}^2.
\end{equation}
To estimate
$\|\sqrt{\rho}\,u\cdot\nabla u\|_{L^2}$, we first bound
$\|\nabla u_G\|_{L^6}$. Applying the Dirichlet estimate of
Lemma~\ref{lem_SWZ} to \eqref{rem} and using \eqref{forcegrowth}
and \eqref{pressuretime}, we obtain
\begin{equation}\label{remainderH2}
	\|\nabla u_G\|_{L^6}^2\le C\|u_G\|_{H^2}^2 \le C\left(
	\|\sqrt\rho u_{G,t}\|_{L^2}^2
	+\|\sqrt\rho u\cdot\nabla u\|_{L^2}^2+\mathcal H^{3/2}\right).
\end{equation}
For $3<r<\infty$, it follows from \eqref{pressurebounds}, \eqref{Hcoercivity}, H\"older's inequality and the interpolation inequality that
\begin{equation}\label{N}
	\begin{aligned}
		\|\sqrt{\rho}\,u\cdot\nabla u\|_{L^2}^2
		&\le \|\sqrt{\rho}\,u\|_{L^r}^2
		\|\nabla u\|_{L^{2r/(r-2)}}^2 \\
		&\le C\|\sqrt{\rho}\,u\|_{L^r}^2
		\left(\|\nabla u_G\|_{L^{2r/(r-2)}}^2 +\|\nabla u_P\|_{L^{2r/(r-2)}}^2 \right) \\
		&\le C\|\sqrt{\rho}\,u\|_{L^r}^2
		\left(\|\nabla u_G\|_{L^{2}}^{(2r - 6)/r}\|\nabla u_G\|_{L^{6}}^{6/r} +1 \right) \\
		&\le C\|\sqrt{\rho}\,u\|_{L^r}^2
		\left(1+\mathcal H^{(r-3)/r}\|\nabla u_G\|_{L^6}^{6/r}\right) \\
		&\le \varepsilon\|\nabla u_G\|_{L^6}^2
		+C_\varepsilon\left(1+\|\sqrt{\rho}\,u\|_{L^r}^{2r/(r-3)}\right)\mathcal H,
	\end{aligned}
\end{equation}
where we used $\mathcal H\ge1$. Given any $\delta>0$, we substitute \eqref{remainderH2} into \eqref{N} and choose $\varepsilon$ sufficiently small, depending on $\delta$, to absorb the convection term on the right-hand side. This gives
\begin{equation}\label{Nabs}
	\|\sqrt{\rho}\,u\cdot\nabla u\|_{L^2}^2
	\le\delta\|\sqrt{\rho}\,u_{G,t}\|_{L^2}^2
	+C_\delta\left(1+\|\sqrt{\rho}\,u\|_{L^r}^{2r/(r-3)}\right)\mathcal H
	+C_\delta\mathcal H^{3/2}.
\end{equation}
For $r=\infty$, \eqref{Nabs} also holds with the exponent $2r/(r-3)$ replaced by $2$. Indeed, H\"older's inequality and \eqref{Hcoercivity} give
\[
\|\sqrt{\rho}\,u\cdot\nabla u\|_{L^2}^2
\le \|\sqrt{\rho}\,u\|_{L^\infty}^2\|\nabla u\|_{L^2}^2
\le C\|\sqrt{\rho}\,u\|_{L^\infty}^2\mathcal H.
\]
Substituting \eqref{Nabs} into \eqref{I_3_1} and taking $\delta=1/16$, we obtain
\[
|I_3|
\le \frac12\|\sqrt{\rho}\,u_{G,t}\|_{L^2}^2
+C\bigl(1+\|\sqrt{\rho}\,u\|_{L^r}^{2r/(r-3)}\bigr)\mathcal H
+C\mathcal H^{3/2}.
\]
Combining the estimates for $I_1$, $I_2$, and $I_3$ together,
 we conclude from \eqref{coupledlowfluidtest} that
\begin{equation}\label{fluidineq}
	\begin{aligned}
		&\frac{\mathrm d}{\mathrm dt}\left(
		\lambda\|\nabla u_G\|_{L^2}^2
		+(\lambda+\eta)\|\Div u_G\|_{L^2}^2\right)
		+\frac12\|\sqrt{\rho}\,u_{G,t}\|_{L^2}^2\\
		&\qquad\le
		C\bigl(1+\|\sqrt{\rho}\,u\|_{L^r}^{2r/(r-3)}\bigr)\mathcal H
		+C\mathcal H^{3/2}.
	\end{aligned}
\end{equation}

We now turn to the phase contribution $J_1$, $J_2$ and $J_3$ in \eqref{Qidentity}. Integrating the phase equation \eqref{phase} over $\Omega$ and using the homogeneous Neumann condition for $\mu$, we obtain
\[
\int_\Omega\rho\phi_t\dd
=-\int_\Omega\rho u\cdot\nabla\phi\dd.
\]
Then, by the weighted Poincar\'e inequality \eqref{weightedmean} and the basic energy estimate \eqref{basicbounds}, we have
\begin{equation}\label{zmean}
	\begin{aligned}
		 \|\phi_t\|_{H^1} &\le C(\|\nabla\phi_t\|_{L^2} + \left|\int_\Omega\rho\phi_t\dd\right|)\\
		   &\le C( \|\nabla\phi_t\|_{L^2} + \|\sqrt{\rho}u \|_{L^2} \|\nabla\phi\|_{L^2})\\
		 &\le C(1+\|\nabla\phi_t\|_{L^2})
	\end{aligned}
\end{equation}
For $J_1$, after integration by parts, it follows from \eqref{Hcoercivity}, \eqref{Fbound} and \eqref{zmean} that
\begin{equation*}
	\begin{aligned}
		|J_1|
		&=\left|\int_\Omega \Div (\rho u)  (\mu-F(\phi))\phi_t \dd\right| = \left|\int_\Omega\rho u\cdot
		\nabla\bigl((\mu-F(\phi))\phi_t\bigr)\dd\right| \\
		&\le C\|u\|_{L^6}\Bigl(
		\|\nabla(\mu-F(\phi))\|_{L^2}\|\phi_t\|_{L^3}
		+\|\mu-F(\phi)\|_{L^3}\|\nabla\phi_t\|_{L^2}
		\Bigr) \\
		&\le C\mathcal H\bigl(1+\|\nabla\phi_t\|_{L^2}\bigr) \\
		&\le \varepsilon\|\nabla\phi_t\|_{L^2}^2
		+C_\varepsilon\mathcal H^2.
	\end{aligned}
\end{equation*}
For $J_2$, the bound $F'(\phi)=3\phi^2-1\ge-1$ gives
$J_2\le C \|\sqrt{\rho}\phi_t\|_{L^2}^2$.
Testing \eqref{phase} with $\phi_t$ and integrating by parts yields
\begin{equation*}
	\begin{aligned}
		\|\sqrt\rho\,\phi_t\|_{L^2}^2
		&\le \|\nabla\mu\|_{L^2}\|\nabla\phi_t\|_{L^2}
		+C\|u\|_{L^6}\|\nabla\phi\|_{L^2}\|\phi_t\|_{L^3}\\
		&\le C\mathcal H^{1/2}\bigl(1+\|\nabla\phi_t\|_{L^2}\bigr)\\
		&\le \varepsilon\|\nabla\phi_t\|_{L^2}^2+C_\varepsilon\mathcal H .
	\end{aligned}
\end{equation*}
where in the last inequality we used \eqref{zmean}. Therefore,
\[
J_2\le \varepsilon \|\nabla\phi_t\|_{L^2}^2
+C_\varepsilon\mathcal H.
\]

As for $J_3$, the product rule gives
\begin{equation*}
 \partial_t(\rho u\cdot\nabla\phi)
 =\rho_tu\cdot\nabla\phi+\rho u_t\cdot\nabla\phi
           +\rho u\cdot\nabla\phi_t.
\end{equation*}
We denote the corresponding three integrals in $J_3$ by
$J_{31}$, $J_{32}$, and $J_{33}$, respectively. For $J_{31}$, notice that \eqref{mass} gives the exact expression
\begin{align*}
 \int_\Omega\rho_t(u\cdot\nabla\phi)\mu\dd
 =\int_\Omega\rho u_j\bigl(\partial_j u_k\,\partial_k\phi\,\mu
 +u_k\partial_{jk}\phi\,\mu
 +u_k\partial_k\phi\,\partial_j\mu\bigr)\dd,
\end{align*}
where repeated spatial indices are summed. By H\"older's inequality,
\eqref{Hcoercivity}, \eqref{mu_H1} and \eqref{phiH2}, the absolute values of the
three integrals on the right-hand side are bounded, respectively, by
\begin{align*}
 C\|u\|_{L^6}\|\nabla u\|_{L^2}\|\nabla\phi\|_{L^6}\|\mu\|_{L^6}
       &\le C\mathcal H^2,\\
 C\|u\|_{L^6}^2\|\nabla^2\phi\|_{L^2}\|\mu\|_{L^6}
       &\le C\mathcal H^2,\\
 C\|u\|_{L^6}^2\|\nabla\phi\|_{L^6}\|\nabla\mu\|_{L^2}
       &\le C\mathcal H^2.
\end{align*}
Thus $|J_{31}|\le C\mathcal H^2$.

To estimate $J_{32}$, we use $u_t=u_{G,t}+u_{P,t}$ and note that
\[
 \|\sqrt\rho\,\mu\nabla\phi\|_{L^2}
             \le C\|\mu\|_{L^6}\|\nabla\phi\|_{L^3}
             \le C\mathcal H^{3/4}.
\]
Consequently, \eqref{pressuretime}
and Young's inequality give
\begin{equation*}
	\begin{aligned}
		|J_{32}| = \left|\int_\Omega\rho u_t\cdot\nabla\phi\,\mu\dd\right|
		&\le \|\sqrt\rho\,\mu\nabla\phi\|_{L^2}\left(\|\sqrt\rho u_{G,t}\|_{L^2}+\|\sqrt\rho u_{P,t}\|_{L^2}\right)\\
		&\le C\left(\|\sqrt\rho u_{G,t}\|_{L^2}+\mathcal H^{1/2}\right)
		\mathcal H^{3/4}\notag\\
		&\le\varepsilon\|\sqrt\rho u_{G,t}\|_{L^2}^2
		+C_\varepsilon\mathcal H^{3/2}.
	\end{aligned}
\end{equation*}
where we used $\mathcal H\ge1$.
Finally,
\begin{align*}
 |J_{33}| = \left|\int_\Omega\rho u\cdot\nabla\phi_t\,\mu\dd\right|
 &\le C\|u\|_{L^6}\|\mu\|_{L^3}\|\nabla\phi_t\|_{L^2}\notag\\
 &\le\varepsilon\|\nabla\phi_t\|_{L^2}^2
                         +C_\varepsilon\mathcal H^2.
\end{align*}
Combining the estimates for $J_1$, $J_2$, and $J_3$ in
\eqref{Qidentity}, and choosing $\varepsilon$ sufficiently small to
absorb the terms involving $\nabla\phi_t$, we obtain
\begin{equation}\label{Qinequality}
	\frac{\mathrm d}{\mathrm dt}\left(
	\frac12\|\nabla\mu\|_{L^2}^2
	+\int_\Omega\rho u\cdot\nabla\phi \mu\dd\right)
	+\frac12\|\nabla\phi_t\|_{L^2}^2
	 \le
	\varepsilon\|\sqrt{\rho}u_{G,t}\|_{L^2}^2
	+C_\varepsilon\mathcal H^2.
\end{equation}
Here we used $\mathcal H\ge1$ to absorb the lower powers of $\mathcal H$
into $\mathcal H^2$.

Adding \eqref{fluidineq} and \eqref{Qinequality}, and taking $\varepsilon$ sufficiently small, we obtain
\begin{equation}\label{gronwall}
	\begin{aligned}
		\mathcal H'(t)
		+c_1\|\sqrt{\rho}\,u_{G,t}\|_{L^2}^2
		+c_2\|\nabla\phi_t\|_{L^2}^2
		&\le C\left(
		1+\|\sqrt{\rho} u\|_{L^r}^{\frac{2r}{r-3}}\right) \mathcal H(t)
		+C \mathcal H^2(t) \\
		&\le C\left(
		1+\|\sqrt{\rho}\,u\|_{L^r}^{\frac{2r}{r-3}}
		+\|\nabla u\|_{L^2}^2+\|\nabla\mu\|_{L^2}^2
		\right)\mathcal H,
	\end{aligned}
\end{equation}
where in the last inequality we applied the upper bound
in \eqref{Hcoercivity} to one factor of $\mathcal H^2$.

\smallskip\noindent\textit{Step 4. Closing the estimate.}
From \eqref{finite} and \eqref{basicbounds}, the coefficient of $\mathcal H$ on the right-hand side of \eqref{gronwall} is integrable uniformly for $T<T^*$.  Since the initial data bound
$\mathcal H(0)$, Gronwall's inequality therefore gives
\begin{equation}\label{coupled}
	\operatorname*{ess\,sup}_{0<t<T}\mathcal H(t)
	+\int_0^{T}\left(
	\|\sqrt{\rho}\,u_{G,t}\|_{L^2}^2
	+\|\nabla\phi_t\|_{L^2}^2\right)\dt
	\le C.
\end{equation}
Combining \eqref{coupled} with \eqref{Hcoercivity}, \eqref{mu_H1}, \eqref{phiH2} and \eqref{zmean}, we obtain
\[
 u, \mu\in L^\infty(0,T;H^1),
\qquad \phi \in L^\infty(0,T;H^2),
\qquad \phi_t\in L^2(0,T;H^1).
\]
Moreover, the decomposition $u_t=u_{G,t}+u_{P,t}$ and \eqref{pressuretime} give
\[
\int_0^{T}\|\sqrt{\rho}\,u_t\|_{L^2}^2\dt
\le C\int_0^{T}\left(
\|\sqrt{\rho}\,u_{G,t}\|_{L^2}^2+\mathcal H\right)\dt
\le C.
\]
Integrating \eqref{Nabs} and using \eqref{coupled} and the Serrin condition \eqref{finite}, we also obtain
\[
\int_0^{T}\|\sqrt{\rho}\,u\cdot\nabla u\|_{L^2}^2\dt\le C,
\]
which implies
\[
\int_0^{T}\|\sqrt{\rho}\,\dot u\|_{L^2}^2\dt\le C.
\]

Finally, note that \eqref{rem} can be written as $\mathcal L u_G=\rho\dot u-\rho (\mu - F(\phi))\nabla \phi$.  One deduces from  \eqref{forcegrowth}, \eqref{coupled} and Lemma~\ref{lem_SWZ} that
\[
\|u_G\|_{H^2}
\le C\bigl(\|\rho\dot u\|_{L^2}+\|\rho  (\mu - F(\phi))\nabla \phi\|_{L^2}\bigr)
\le C\bigl(1+\|\sqrt{\rho}\,\dot u\|_{L^2}\bigr).
\]
By the Sobolev embedding $H^2(\Omega)\hookrightarrow L^\infty(\Omega)$ and the bound for $u_P$ in \eqref{pressurebounds}, we conclude that
\[
\int_0^{T}\|u\|_{L^\infty}^2\dt
\le C\int_0^{T}\left(1+\|u_G\|_{H^2}^2\right)\dt
\le C.
\]
This completes the proof of \eqref{firstfluidbound}.
\end{proof}

As a consequence of Lemma~\ref{coupledlow}, we have the following result.
\begin{lemma}\label{phaseW26}
	Suppose that \eqref{finite} holds. Then, for every $0<T<T^*$,
	\begin{equation}\label{lowphasebound}
		\operatorname*{ess\,sup}_{0<t<T}\|\phi\|_{W^{2,6}}
		+\int_0^T\|\dot\phi\|_{H^1}^2\dt
		\le C.
	\end{equation}
\end{lemma}
\begin{proof}
	By Lemma~\ref{coupledlow} and Sobolev embedding,
	$\|\mu\|_{L^6}+\|\phi\|_{L^\infty}\le C$.
	Since $F(\phi)=\phi^3-\phi$, the chemical potential equation
	\eqref{chemical} and the density bound \eqref{finite} give
	\[
	\|\Delta\phi\|_{L^6}
	\le \|\rho\|_{L^\infty}
	\bigl(\|\mu\|_{L^6}+\|F(\phi)\|_{L^6}\bigr)
	\le C.
	\]
	As $\partial_n\phi=0$ on $\partial\Omega$, the Neumann elliptic
	estimate yields
	\[
	\|\phi\|_{W^{2,6}}
	\le C\bigl(\|\Delta\phi\|_{L^6}+\|\phi\|_{L^6}\bigr)
	\le C.
	\]
	By the product rule and the uniform bounds obtained above,
	\begin{align*}
		\|u\cdot\nabla\phi\|_{H^1}
		&\le C\bigl(\|u\|_{H^1}\|\nabla\phi\|_{L^\infty}
		+\|u\|_{L^6}\|\nabla^2\phi\|_{L^3}\bigr)\\
		&\le C\|u\|_{H^1}\|\phi\|_{W^{2,6}}
		\le C.
	\end{align*}
	Since $\dot\phi=\phi_t+u\cdot\nabla\phi$,
	Lemma~\ref{coupledlow} gives
	\[
	\int_0^T\|\dot\phi\|_{H^1}^2\dt\le C.
	\]
	This proves \eqref{lowphasebound}.
\end{proof}

Next, we consider the estimate for the material derivatives of $u$.
\begin{lemma}\label{acceleration}
	Suppose that \eqref{finite} holds. Then for any $0<T<T^*$,
	\begin{equation}\label{accelerationbound}
		\operatorname*{ess\,sup}_{0<t<T}
		\|\sqrt{\rho}\,\dot u\|_{L^2}^2
		+\int_0^{T}\|\nabla\dot u\|_{L^2}^2\,\mathrm{d}t
		\le C.
	\end{equation}
\end{lemma}

\begin{proof}
	Motivated by \cite{HLX}, we apply
	$\partial_t+\operatorname{div}(u\,\cdot)$ to the $i$-th component
	of \eqref{momentum}, multiply by $\dot u_i$, sum over $i$. After integrating by parts and moving the principal viscous terms to the left, we obtain
	\begin{equation}\label{acc-expanded}
		\begin{aligned}
			\frac12\frac{\mathrm{d}}{\mathrm{d}t}
			\|\sqrt{\rho}\,\dot u\|_{L^2}^2
			+\lambda\|\nabla\dot u\|_{L^2}^2
			+(\lambda+\eta)\|\operatorname{div}\dot u\|_{L^2}^2
			=\sum_{i=1}^{4} N_i,
		\end{aligned}
	\end{equation}
where the terms $N_i$ take the following forms:
	\begin{align*}
		N_1
		={}&-(\gamma-1)\int_\Omega
		p(\operatorname{div}u)(\operatorname{div}\dot u)\,\mathrm{d}x
		-\int_\Omega
		p(\partial_i u_j)(\partial_j\dot u_i)\,\mathrm{d}x,\\[3pt]
		N_2
		={}&\lambda
		\int_\Omega
		(\partial_j\dot u_i)(\partial_j u_k)(\partial_k u_i)\,\mathrm{d}x
		-\lambda\int_\Omega
		(\partial_j\dot u_i)(\operatorname{div}u)
		(\partial_j u_i)\,\mathrm{d}x\\
		&+\lambda\int_\Omega
		(\partial_j\dot u_i)(\partial_k u_i)(\partial_k u_j)\,\mathrm{d}x,\\[3pt]
		N_3
		={}&(\lambda+\eta)\int_\Omega
		(\operatorname{div}\dot u)
		\bigl[(\partial_\ell u_k)(\partial_k u_\ell)
		-(\operatorname{div}u)^2\bigr]\,\mathrm{d}x\\
		&+(\lambda+\eta)\int_\Omega
		(\partial_j\dot u_i)(\operatorname{div}u)
		(\partial_i u_j)\,\mathrm{d}x,\\[3pt]
		N_4
		={}&\int_\Omega(\partial_j\dot u_i)
		D_t\left(\partial_i\phi\,\partial_j\phi
		-\frac12|\nabla\phi|^2\delta_{ij}\right)\,\mathrm{d}x\\
		&+\int_\Omega(\partial_j\dot u_i)(\operatorname{div}u)
		\left(\partial_i\phi\,\partial_j\phi
		-\frac12|\nabla\phi|^2\delta_{ij}\right)\,\mathrm{d}x\\
		&-\int_\Omega(\partial_j\dot u_i)(\partial_k u_j)
		\left(\partial_i\phi\,\partial_k\phi
		-\frac12|\nabla\phi|^2\delta_{ik}\right)\,\mathrm{d}x.
	\end{align*}
	By \eqref{finite}, \eqref{firstfluidbound}, and Young's
	inequality, we have
	\[
	|N_1|
	\le C\|p\|_{L^\infty}\|\nabla u\|_{L^2}
	\|\nabla\dot u\|_{L^2}
	\le \varepsilon\|\nabla\dot u\|_{L^2}^2+C_\varepsilon.
	\]
	The two viscous contributions satisfy
	\[
	|N_2|+|N_3|
	\le C\|\nabla\dot u\|_{L^2}\|\nabla u\|_{L^4}^2
	\le \varepsilon\|\nabla\dot u\|_{L^2}^2
	+C_\varepsilon\|\nabla u\|_{L^4}^4.
	\]
	For the capillary contribution, expanding all three terms gives
	\begin{align*}
		N_4={}&
		\int(\partial_j\dot u_i)(\partial_i\dot\phi)(\partial_j\phi)\dd
		+\int(\partial_j\dot u_i)(\partial_i\phi)(\partial_j\dot\phi)\dd
		-\int(\Div\dot u)(\partial_\ell\phi)(\partial_\ell\dot\phi)\dd\\
		&-\int(\partial_j\dot u_i)(\partial_i u_k)(\partial_k\phi)(\partial_j\phi)\dd
		-\int(\partial_j\dot u_i)(\partial_j u_k)(\partial_i\phi)(\partial_k\phi)\dd\\
		&+\int(\Div\dot u)(\partial_\ell u_k)(\partial_\ell\phi)(\partial_k\phi)\dd
		+\int(\partial_j\dot u_i)(\Div u)(\partial_i\phi)(\partial_j\phi)\dd\\
		&-\frac12\int(\Div\dot u)(\Div u)|\nabla\phi|^2\dd
		-\int(\partial_j\dot u_i)(\partial_i\phi)(\partial_k\phi)(\partial_k u_j)\dd\\
		&+\frac12\int(\partial_j\dot u_i)|\nabla\phi|^2(\partial_i u_j)\dd .
	\end{align*}
	Applying H\"older's inequality and Young's inequality, we obtain
	\begin{align*}
		|N_4|
		&\le C\|\nabla\dot u\|_{L^2}
		\left(
		\|\nabla\phi\|_{L^\infty}\|\nabla\dot\phi\|_{L^2}
		+\|\nabla\phi\|_{L^\infty}^2\|\nabla u\|_{L^2}
		\right)\\
		&\le \varepsilon\|\nabla\dot u\|_{L^2}^2
		+C_\varepsilon\bigl(1+\|\nabla\dot\phi\|_{L^2}^2\bigr),
	\end{align*}
	where the last inequality follows from \eqref{firstfluidbound} and
	\eqref{lowphasebound}.
	
	Substituting the four estimates into \eqref{acc-expanded} and taking
	$\varepsilon$ sufficiently small, we obtain
	\begin{equation}\label{accineq0}
		\frac12\frac{\mathrm{d}}{\mathrm{d}t}
		\|\sqrt{\rho}\,\dot u\|_{L^2}^2
		+c\|\nabla\dot u\|_{L^2}^2
		\le C\bigl(1+\|\nabla u\|_{L^4}^4
		+\|\nabla\dot\phi\|_{L^2}^2\bigr).
	\end{equation}
	To control  $\|\nabla u\|_{L^4}^4$ on the right-hand side of \eqref{accineq0}, recall the splitting
	\begin{equation*}
		u=u_P+u_G,\qquad
		\mathcal L u_P=\nabla p,\qquad
		\mathcal L u_G=\rho\dot u+(\Delta\phi)\nabla\phi.
	\end{equation*}
	By \eqref{pressurebounds}, $\|\nabla u_P\|_{L^6}\le C$. Besides, Lemma~\ref{lem_SWZ} and \eqref{lowphasebound} imply
	\begin{align*}
		\|u_G\|_{H^2}
		\le C\bigl(
		\|\rho\dot u\|_{L^2}
		+\|(\Delta\phi)\nabla\phi\|_{L^2}\bigr)
		\le C\bigl(1+\|\sqrt{\rho}\,\dot u\|_{L^2}\bigr).
	\end{align*}
	Combining the estimates for $u_P$ and $u_G$, we obtain
	\begin{equation*}
		\|\nabla u\|_{L^6} \le \|\nabla u_P\|_{L^6} + \|\nabla u_G\|_{L^6}
		\le C\bigl(1+\|\sqrt{\rho}\,\dot u\|_{L^2}\bigr).
	\end{equation*}
	This, together with the interpolation inequality and 	\eqref{firstfluidbound}, yields
	\begin{align*}
		\|\nabla u\|_{L^4}^4
		&\le \|\nabla u\|_{L^2}\|\nabla u\|_{L^6}^3\notag\\
		&\le C\bigl(1+\|\sqrt{\rho}\,\dot u\|_{L^2}\bigr)
		\bigl(1+\|\sqrt{\rho}\,\dot u\|_{L^2}^2\bigr).
	\end{align*}
	The estimates now close. Indeed, \eqref{firstfluidbound} and
	\eqref{lowphasebound} give
	\[
	1+\|\sqrt{\rho}\,\dot u\|_{L^2}
	+\|\nabla\dot\phi\|_{L^2}^2\in L^1(0,T).
	\]
	{
We apply Gronwall's inequality from a fixed regular time
$\tau$ in the initial local existence interval, and then integrate
\eqref{accineq0} to bound the dissipation. The local strong
solution controls $[0,\tau]$. Since $\tau$ is fixed independently
of $T$, this proves \eqref{accelerationbound} uniformly for
$T<T^*$.
}
\end{proof}

Then, we can establish the following estimate for $\|\rho\|_{W^{1,q}}$ and $\|u\|_{H^2}$.
\begin{lemma}\label{densitygradient}
	Under the condition \eqref{finite}, for any $0<T<T^*$, with $q\in(3,6)$ fixed as in Theorem~\ref{main}, it holds that
\begin{equation}\label{densitygradientbound}
 \operatorname*{ess\,sup}_{0<t<T}\big(\|\rho\|_{W^{1,q}} + \|u\|_{H^2}\big)
                       +\int_0^{T}\| u\|_{W^{2,q}}^2\dt\le C.
\end{equation}
\end{lemma}
\begin{proof}
	Differentiating \eqref{mass} with respect to $x$ gives
	\[
	(\nabla\rho)_t+(u\cdot\nabla)\nabla\rho
	+(\nabla u)^T\nabla\rho
	+(\operatorname{div}u)\nabla\rho
	+\rho\nabla\operatorname{div}u =0.
	\]
	Testing it with $q |\nabla\rho|^{q-2}\nabla\rho$ and integrating the resulting equation on $\Omega$, we obtain
	\[
	\frac{\mathrm{d}}{\mathrm{d}t}
	\|\nabla\rho\|_{L^q}^q
	\le C\|\nabla u\|_{L^\infty}\|\nabla\rho\|_{L^q}^q
	+C\|\nabla^2u\|_{L^q}\|\nabla\rho\|_{L^q}^{q-1}.
	\]
	Consequently,
	\begin{equation}\label{transportgradient}
		\frac{\mathrm{d}}{\mathrm{d}t}\|\nabla\rho\|_{L^q}
		\le C\|\nabla u\|_{L^\infty}\|\nabla\rho\|_{L^q}
		+C\|\nabla^2u\|_{L^q}.
	\end{equation}
	
	To control the right-hand side of \eqref{transportgradient}, we use
	the decomposition $u=u_P+u_G$. We first estimate the pressure component $u_P$.
	Since $\nabla p=\Div(pI)$, the Dirichlet estimates \eqref{lame2} and
	\eqref{lamebmo} give
	\[
	\|\nabla u_P\|_{W^{1,q}}\le C\|\nabla p\|_{L^q},
	\qquad
	\|\nabla u_P\|_{\mathrm{BMO}}
	\le C\bigl(\|p\|_{L^\infty}+\|p\|_{L^2}\bigr)\le C.
	\]
	Applying the logarithmic estimate of Lemma~\ref{lem_log} and using
	$\nabla p=\gamma\rho^{\gamma-1}\nabla\rho$, we obtain
	\[
	\|\nabla u_P\|_{L^\infty}
	\le C\bigl(1+\log(e+\|\nabla\rho\|_{L^q})\bigr).
	\]
	For $u_G$, we estimate the two terms on the right-hand side of
	\eqref{split1}. By \eqref{chemical}, the density bound, and
	\eqref{firstfluidbound},
	\[
	\|\Delta\phi\|_{L^6}
	\le C\bigl(\|\mu\|_{L^6}+\|F(\phi)\|_{L^6}\bigr)\le C.
	\]
	Since $q<6$ and $\Omega$ is bounded, \eqref{lowphasebound} then gives
	\[
	\|(\Delta\phi)\nabla\phi\|_{L^q}
	\le C\|\Delta\phi\|_{L^6}\|\nabla\phi\|_{L^\infty}\le C.
	\]
	Moreover, $\dot u$ has zero trace on $\partial\Omega$, so Sobolev's
	inequality and the density bound yield
	\[
	\|\rho\dot u\|_{L^q}\le C\|\dot u\|_{L^6}
	\le C\|\nabla\dot u\|_{L^2}.
	\]
	Consequently, \eqref{accelerationbound} implies
	\begin{equation}\label{Gintegrable}
		\int_0^T\left(
		\|\rho\dot u\|_{L^q}^2+\|(\Delta\phi)\nabla\phi\|_{L^q}^2
		\right)\dt\le C.
	\end{equation}
	Applying \eqref{lame2} to \eqref{split1} and using $q>3$, we find
	\[
	\|\nabla u_G\|_{L^\infty}
	\le C\|u_G\|_{W^{2,q}}
	\le C\bigl(1+\|\rho\dot u\|_{L^q}\bigr).
	\]
	Combining the estimates for $u_P$ and $u_G$, we conclude that
	\begin{equation}\label{logvelocity}
		\|\nabla u\|_{L^\infty}
		\le C\bigl(1+\log(e+\|\nabla\rho\|_{L^q})
		+\|\rho\dot u\|_{L^q}\bigr)
	\end{equation}
	and
	\begin{equation}\label{secondvelocity}
		\|\nabla^2u\|_{L^q}
		\le C\bigl(1+\|\nabla\rho\|_{L^q}+\|\rho\dot u\|_{L^q}\bigr).
	\end{equation}
	 Substituting \eqref{logvelocity} and \eqref{secondvelocity} into
	 \eqref{transportgradient}, we obtain
	 \[
	 \frac{\mathrm d}{\mathrm dt}\|\nabla\rho\|_{L^q}
	 \le C\bigl(1+\log(e+\|\nabla\rho\|_{L^q})
	 +\|\rho\dot u\|_{L^q}\bigr)
	 \bigl(e+\|\nabla\rho\|_{L^q}\bigr).
	 \]
	
	 Set $Y(t)=e+\|\nabla\rho(t)\|_{L^q}$. The preceding
	 inequality then becomes
	 \[
	 Y'(t)\le C\bigl(1+\log Y(t)+\|\rho\dot u\|_{L^q}\bigr)Y(t).
	 \]
	 Dividing it by $Y$ gives
	 \[
	 (\log Y)'\le C\log Y+C\bigl(1+\|\rho\dot u\|_{L^q}\bigr).
	 \]
	 By \eqref{Gintegrable} and H\"older's inequality, the term $C\bigl(1+\|\rho\dot u\|_{L^q}\bigr)$ is
	 integrable in time uniformly for $T<T^*$. Since $\rho_0\in W^{1,q}$,
	 Gronwall's inequality yields a uniform bound for $\log Y$. Together
	 with the density bound in \eqref{finite}, this gives
	 \[
	 \operatorname*{ess\,sup}_{0<t<T}\|\rho(t)\|_{W^{1,q}}\le C.
	 \]
	
	 It remains to estimate $u$. Applying \eqref{lame2} to \eqref{momentum} with exponent $2$, we obtain
	 \[
	 \begin{aligned}
	 	\|u\|_{H^2}
	 	&\le C\bigl(\|\nabla p\|_{L^2}+\|\rho\dot u\|_{L^2}
	 	+\|(\Delta\phi)\nabla\phi\|_{L^2}\bigr)\\
	 	&\le C\bigl(1+\|\nabla\rho\|_{L^q}
	 	+\|\sqrt\rho\,\dot u\|_{L^2}\bigr)\le C.
	 \end{aligned}
	 \]
	  With exponent $q$, the same Dirichlet
	 estimate  \eqref{lame2} yields
	 \[
	 \|u\|_{W^{2,q}}
	 \le C\bigl(\|\nabla\rho\|_{L^q}+\|\rho\dot u\|_{L^q}
	 +\|(\Delta\phi)\nabla\phi\|_{L^q}\bigr).
	 \]
	 After squaring the above inequalities and integrating in time, we deduce from \eqref{Gintegrable}
	 and the uniform bound for $\|\nabla\rho\|_{L^q}$ that
	 \[
	 \int_0^T\|u\|_{W^{2,q}}^2\dt\le C.
	 \]
	 This proves \eqref{densitygradientbound}.
\end{proof}

At this stage, we record some additional regularity needed
for the final phase estimate.

\begin{lemma}\label{phase-preparation}
	Suppose that \eqref{finite} holds. Then, for every $0<T<T^*$, with $q\in(3,6)$ fixed as in Theorem~\ref{main},
	\begin{equation}\label{phase-preparation-bound}
		\begin{aligned}
			\operatorname*{ess\,sup}_{0<t<T}
			\left(\|\phi\|_{H^3}^2+\|\rho_t\|_{L^q}^2\right)
			+\int_0^T\left(
			\|\mu\|_{H^3}^2+\|u_t\|_{H^1}^2
			+\|\rho_{tt}\|_{(H^1)^*}^2
			\right)\dt
			\le C.
		\end{aligned}
	\end{equation}
\end{lemma}

\begin{proof}
	Since $F(\phi)=\phi^3-\phi$, \eqref{firstfluidbound} gives
	\[
	\|F(\phi)\|_{H^1}
	\le C\bigl(1+\|\phi\|_{L^\infty}^2\bigr)\|\phi\|_{H^1}
	\le C.
	\]
	Therefore, one deduces from
	\eqref{densitygradientbound} that
	\[
	\|\rho(\mu-F(\phi))\|_{H^1}
	\le C\|\rho\|_{W^{1,q}}\|\mu-F(\phi)\|_{H^1}
	\le C.
	\]
	Applying the standard Neumann elliptic estimate to
	\eqref{chemical} and \eqref{phase}, respectively, we obtain
	\[
	\|\phi\|_{H^3}
	\le C\bigl(
	\|\rho(\mu-F(\phi))\|_{H^1}+\|\phi\|_{L^2}\bigr)
	\le C,
	\]
	and
	\[
	\|\mu\|_{H^3}
	\le C\bigl(\|\rho\dot\phi\|_{H^1}+\|\mu\|_{L^2}\bigr)
	\le C\bigl(1+\|\dot\phi\|_{H^1}\bigr).
	\]
	The latter estimate, together with \eqref{lowphasebound}, further implies
	\[
	\int_0^T\|\mu\|_{H^3}^2\dt\le C.
	\]
	Next, the product rule, Sobolev embedding, and
	\eqref{densitygradientbound} give
	\begin{align*}
		\|u\cdot\nabla u\|_{H^1}
		&\le C\bigl(
		\|u\|_{L^\infty}\|\nabla u\|_{L^2}
		+\|\nabla u\|_{L^4}^2
		+\|u\|_{L^\infty}\|\nabla^2u\|_{L^2}\bigr)\\
		&\le C\|u\|_{H^2}^2
		\le C.
	\end{align*}
	Using $u_t=\dot u-u\cdot\nabla u$, Poincar\'e's inequality
	for $\dot u$, and \eqref{accelerationbound}, we obtain
	\[
	\int_0^T\|u_t\|_{H^1}^2\dt
	\le C\int_0^T\bigl(1+\|\nabla\dot u\|_{L^2}^2\bigr)\dt
	\le C.
	\]
	Moreover, it follows from \eqref{mass} and \eqref{densitygradientbound} that
	\[
	\|\rho_t\|_{L^q}
	\le \|u\|_{L^\infty}\|\nabla\rho\|_{L^q}
	+C\|\rho\|_{L^\infty}\|\nabla u\|_{L^q}
	\le C.
	\]
	Finally, differentiating the weak form of \eqref{mass}
	in time gives, for every $\psi\in H^1(\Omega)$,
	\[
	\langle\rho_{tt},\psi\rangle
	=\int_\Omega(\rho_tu+\rho u_t)\cdot\nabla\psi\,\mathrm{d}x.
	\]
	Consequently,
	\begin{align*}
		\|\rho_{tt}\|_{(H^1)^*}^2
		&\le 2\|\rho_tu\|_{L^2}^2+2\|\rho u_t\|_{L^2}^2\\
		&\le C\|\rho_t\|_{L^q}^2\|u\|_{L^\infty}^2
		+C\|u_t\|_{L^2}^2\\
		&\le C\bigl(1+\|u_t\|_{L^2}^2\bigr).
	\end{align*}
	Integrating it in time proves the remaining bound
	in \eqref{phase-preparation-bound}.
\end{proof}

Finally, we establish a second key estimate in the proof. It provides
the uniform $H^3$ bound for $\mu$ as required for continuation.
\begin{lemma}\label{endpointphase}
	Suppose that \eqref{finite} holds. Then, for every $0<T<T^*$,
	\begin{equation}\label{endpointphasebound}
		\operatorname*{ess\,sup}_{0<t<T}
		\left(\|\phi_t\|_{H^1}^2+\|\mu\|_{H^3}^2\right)
		+\int_0^T\|\mu_t\|_{H^1}^2\dt
		\le C.
	\end{equation}
\end{lemma}

\begin{proof}
	\smallskip\noindent\textit{Step 1. Energy identities.} Differentiating \eqref{phase} and \eqref{chemical} in time gives
	\begin{align}
		&\rho\phi_{tt}+\rho_t\phi_t
		+\partial_t(\rho u\cdot\nabla\phi)
		=\Delta\mu_t,
		\label{phase-t}\\
		&\rho\mu_t
		=-\Delta\phi_t-\rho_t(\mu-F(\phi))
		+\rho F'(\phi)\phi_t.
		\label{chemical-t}
	\end{align}
	We test \eqref{phase-t} with $\mu_t$ and
	\eqref{chemical-t} with $\phi_{tt}$, respectively. After eliminating the common term $\rho\phi_{tt}\mu_t$ and integrating by parts, we obtain
	\begin{equation}\label{limitenergy1}
		\begin{aligned}
			\frac{\mathrm d}{\mathrm dt}E_1(t)+\|\nabla\mu_t\|_{L^2}^2
		={}&-2\int_\Omega\rho_t\phi_t\mu_t\dd
		-\int_\Omega\partial_t(\rho u\cdot\nabla\phi)\mu_t\dd
		\\
		&-\langle\rho_{tt},(\mu-F(\phi))\phi_t\rangle
		\\
		&+\frac32\int_\Omega\rho_t F'(\phi)\phi_t^2\dd
		+\frac12\int_\Omega\rho F''(\phi)\phi_t^3\dd,
		\end{aligned}
	\end{equation}
	where
	\[
		E_1(t)
		=\frac12\|\nabla\phi_t\|_{L^2}^2
		-\int_\Omega\rho_t(\mu-F(\phi))\phi_t\dd
		+\frac12\int_\Omega\rho F'(\phi)\phi_t^2\dd,
	\]
	The time differentiation and testing
	are justified by forward time differences on compact subintervals;
	see Appendix~\ref{app-phase}.
	
	Similarly, we test
	\eqref{phase-t} with $\phi_t$ and use \eqref{chemical-t} to replace
	$\Delta\phi_t$ in the resulting integral. Writing
	\[
	E_2(t)=\frac12\int_\Omega\rho\phi_t^2\dd ,
	\]
	we obtain
	\begin{equation}\label{limitenergy2}
		\begin{aligned}
			\frac{\mathrm d}{\mathrm dt}E_2(t) +\|\sqrt\rho\,\mu_t\|_{L^2}^2
			={}&-\frac12\int_\Omega\rho_t\phi_t^2\dd
			-\int_\Omega\partial_t(\rho u\cdot\nabla\phi)\phi_t\dd\\
			&-\int_\Omega\rho_t(\mu-F(\phi))\mu_t\dd
			+\int_\Omega\rho F'(\phi)\phi_t\mu_t\dd .
		\end{aligned}
	\end{equation}
	
	\smallskip\noindent\textit{Step 2. The corrected energy.}
	To control $\|\phi_t\|_{H^1}$, we define
	\begin{equation}\label{Qdefinition}
		Q(t)=E_1(t)+\kappa E_2(t)+C_0.
	\end{equation}
	We show that $\kappa$ and $C_0$ can be chosen so that $Q$ is
	equivalent to $1+\|\phi_t\|_{H^1}^2$. Indeed, by \eqref{firstfluidbound}, \eqref{phase-preparation-bound},
	and H\"older's inequality,
	\[
	\left|\int_\Omega\rho_t(\mu-F(\phi))\phi_t\dd\right|
	\le \|\rho_t\|_{L^q}\|\mu-F(\phi)\|_{L^2}
	\|\phi_t\|_{L^{2q/(q-2)}}
	\le C\|\phi_t\|_{H^1},
	\]
	where $q>3$. The weighted Poincar\'e inequality \eqref{weightednorm} and Young's
	inequality further give
	\[
	\left|\int_\Omega\rho_t(\mu-F(\phi))\phi_t\dd\right|
	\le \varepsilon\|\nabla\phi_t\|_{L^2}^2
	+C_\varepsilon\|\sqrt\rho\,\phi_t\|_{L^2}^2+C_\varepsilon .
	\]
	Since $F'(\phi)\ge-1$ and $F'(\phi)$ is uniformly bounded,
	we may choose a sufficiently large fixed $\kappa>0$ and then
	$C_0>0$ so that
	\begin{equation}\label{equivalence}
	c\left(1+\|\phi_t\|_{H^1}^2\right)
	\le Q
	\le C\left(1+\|\phi_t\|_{H^1}^2\right).
	\end{equation}
	Increasing $C_0$ if necessary, we may assume that $Q\ge1$. From \eqref{limitenergy1} and \eqref{limitenergy2}, $Q$ satisfies
	\begin{equation}\label{Q-energy-ineq}
		\begin{aligned}
			\frac{\mathrm d}{\mathrm dt}Q(t)
			+\|\nabla\mu_t\|_{L^2}^2
			+\kappa\|\sqrt{\rho}\,\mu_t\|_{L^2}^2
			\le& 2\left|\int_\Omega \rho_t\phi_t\mu_t\dd\right|
			+\left|\int_\Omega \partial_t(\rho u\cdot\nabla\phi)
			(\mu_t+\kappa\phi_t)\dd\right|                         \\
			&
			+\left|\left\langle\rho_{tt},(\mu-F(\phi))\phi_t
			\right\rangle\right|
			+\frac32\left|\int_\Omega \rho_t F'(\phi)\phi_t^2\dd\right|                 \\
			&
			+\frac12\left|\int_\Omega \rho F''(\phi)\phi_t^3\dd\right|
			+\frac{\kappa}{2}\left|\int_\Omega \rho_t\phi_t^2\dd\right|                 \\
			&
			+\kappa\left|\int_\Omega \rho_t(\mu-F(\phi))\mu_t\dd\right|
			+\kappa\left|\int_\Omega \rho F'(\phi)\phi_t\mu_t\dd\right|\\
			=:&\sum_{i=1}^{8}K_i.
		\end{aligned}
	\end{equation}

	\smallskip\noindent\textit{Step 3. A differential inequality for $Q$.}
	We estimate the terms on the right-hand side of \eqref{Q-energy-ineq} in turn.
	To estimate $K_1$, we first control the weighted mean of $\mu_t$.
	Differentiating \eqref{mumean} gives
	\[
	\int_\Omega \rho\mu_t\dd
	=-\int_\Omega \rho_t(\mu-F(\phi))\dd
	+\int_\Omega \rho F'(\phi)\phi_t\dd .
	\]
	By \eqref{firstfluidbound}, \eqref{phase-preparation-bound}, and
	the weighted Poincar\'e inequality \eqref{weightedmean}, it follows that
	\begin{equation}\label{mmeanbound}
		\|\mu_t\|_{H^1}
		\le C\bigl(1+\|\nabla\mu_t\|_{L^2}
		+\|\sqrt{\rho}\,\phi_t\|_{L^2}\bigr)
		\le C\bigl(\|\nabla\mu_t\|_{L^2}+Q^{1/2}\bigr),
	\end{equation}
	where we used $Q\ge1$ in the last inequality.
	Since $q>3$, H\"older's inequality, \eqref{equivalence}, \eqref{phase-preparation-bound} and the Sobolev embedding give
	\[
	\|\rho_t\phi_t\|_{L^2}
	\le \|\rho_t\|_{L^q}\|\phi_t\|_{L^{2q/(q-2)}}
	\le C\|\phi_t\|_{H^1}\le CQ^{1/2}.
	\]
	Thus, by \eqref{mmeanbound} and Young's inequality,
	\[
	K_1
	\le 2\|\rho_t\phi_t\|_{L^2}\|\mu_t\|_{L^2}
	\le \varepsilon\|\nabla\mu_t\|_{L^2}^2+C_\varepsilon Q.
	\]
	As for $K_2$, the product rule, \eqref{densitygradientbound}, and
	\eqref{phase-preparation-bound} yield
	\begin{equation}\label{btbound}
		\begin{aligned}
			\|\partial_t(\rho u\cdot\nabla\phi)\|_{L^2}
			&\le \|\rho_t u\cdot\nabla\phi\|_{L^2}
			+\|\rho u_t\cdot\nabla\phi\|_{L^2}
			+\|\rho u\cdot\nabla\phi_t\|_{L^2} \\
			&\le C\bigl(1+\|u_t\|_{H^1}+\|\phi_t\|_{H^1}\bigr).
		\end{aligned}
	\end{equation}
	This, together with \eqref{mmeanbound} and $Q\ge1$, yields
	\begin{align*}
		K_2
		&\le \|\partial_t(\rho u\cdot\nabla\phi)\|_{L^2}
		\bigl(\|\mu_t\|_{L^2}+\kappa\|\phi_t\|_{L^2}\bigr) \\
		&\le C\bigl(\|u_t\|_{H^1}+Q^{1/2}\bigr)
		\bigl(\|\nabla\mu_t\|_{L^2}+Q^{1/2}\bigr) \\
		&\le \varepsilon\|\nabla\mu_t\|_{L^2}^2
		+C_\varepsilon\bigl(\|u_t\|_{H^1}^2+Q\bigr).
	\end{align*}
	Then, by the embedding
	$H^3(\Omega)\hookrightarrow W^{1,\infty}(\Omega)$, one deduces the following estimate for $K_3$
	\begin{align*}
		K_3
		&\le \|\rho_{tt}\|_{(H^1)^*}
		\|(\mu-F(\phi))\phi_t\|_{H^1} \\
		&\le C\|\rho_{tt}\|_{(H^1)^*}
		\|\mu-F(\phi)\|_{H^3}\|\phi_t\|_{H^1} \\
		&\le C\|\rho_{tt}\|_{(H^1)^*}
		\|\mu-F(\phi)\|_{H^3}Q^{1/2}.
	\end{align*}
	Since $F'(\phi)$ is uniformly bounded, a similar argument to that
	used for $K_1$ gives
	\[
	K_4+K_6
	\le C\|\rho_t\phi_t\|_{L^2}\|\phi_t\|_{L^2}
	\le C\|\phi_t\|_{H^1}^2
	\le CQ.
	\]
	Moreover, the uniform bound on $\rho F''(\phi)$
	and the embedding $H^1(\Omega)\hookrightarrow L^3(\Omega)$ give
	\[
	K_5
	\le \frac12\|\rho F''(\phi)\|_{L^\infty}\|\phi_t\|_{L^3}^3
	\le C\|\phi_t\|_{H^1}^3
	\le CQ^{3/2}.
	\]
	Next, by \eqref{phase-preparation-bound}, \eqref{mmeanbound} and $Q\ge1$, one obtains
	\[
	K_7
	\le \kappa\|\rho_t(\mu-F(\phi))\|_{L^2}\|\mu_t\|_{L^2}
	\le \varepsilon\|\nabla\mu_t\|_{L^2}^2+C_\varepsilon Q.
	\]
	Finally, by Young's inequality, we find
	\begin{align*}
		K_8
		&\le \kappa\|F'(\phi)\|_{L^\infty}
		\|\sqrt{\rho}\,\phi_t\|_{L^2}
		\|\sqrt{\rho}\,\mu_t\|_{L^2} \\
		&\le \frac{\kappa}{2}\|\sqrt{\rho}\,\mu_t\|_{L^2}^2+CQ.
	\end{align*}
	
	Substituting these estimates into \eqref{Q-energy-ineq},
	choosing $\varepsilon$ so that $3\varepsilon\le 1/2$, and using
	$Q\ge1$, we arrive at
	\begin{equation}\label{Qineq}
		\begin{aligned}
			&\frac{\mathrm d}{\mathrm dt}Q
			+\frac12\|\nabla\mu_t\|_{L^2}^2
			+\frac{\kappa}{2}\|\sqrt{\rho}\,\mu_t\|_{L^2}^2 \\
			&\quad\le C\Bigl(1+\|u_t\|_{H^1}^2
			+\|\rho_{tt}\|_{(H^1)^*}\|\mu-F(\phi)\|_{H^3}
			+Q\Bigr)Q .
		\end{aligned}
	\end{equation}

	\smallskip\noindent\textit{Step 4. Closing the estimate.}
	By \eqref{firstfluidbound} and \eqref{equivalence}, we have
	\[
	\int_0^T Q(t)\dt\le C.
	\]
	Since $F(\phi)=\phi^3-\phi$, Lemma~\ref{phase-preparation}
	and the Cauchy--Schwarz inequality give
	\[
	\int_0^T \|\rho_{tt}\|_{(H^1)^*}\|\mu-F(\phi)\|_{H^3}\dt
	\le \|\rho_{tt}\|_{L^2(0,T;(H^1)^*)}
	\|\mu-F(\phi)\|_{L^2(0,T;H^3)}
	\le C.
	\]
	Together with the $L^2(0,T;H^1)$ bound for $u_t$, this gives
	a uniform $L^1(0,T)$ bound for the coefficient of $Q$
	in \eqref{Qineq}.
	
	Applying Gronwall's inequality to \eqref{Qineq}, we obtain
	\[
	\operatorname*{ess\,sup}_{0<t<T} Q(t)
	+\int_0^T \left(
	\|\nabla\mu_t\|_{L^2}^2
	+\|\sqrt{\rho}\,\mu_t\|_{L^2}^2
	\right)\dt
	\le C.
	\]
	This, together with \eqref{equivalence} and the
	weighted Poincar\'e inequality \eqref{weightednorm}, implies
	\[
	\operatorname*{ess\,sup}_{0<t<T}\|\phi_t\|_{H^1}^2
	+\int_0^T\|\mu_t\|_{H^1}^2\dt
	\le C.
	\]
	Finally, applying the Neumann elliptic estimate to
	\eqref{phase}, we obtain
	\[
	\begin{aligned}
		\|\mu\|_{H^3}
		&\le C\bigl(\|\rho\dot\phi\|_{H^1}+\|\mu\|_{L^2}\bigr) \\
		&\le C\|\rho\|_{W^{1,q}}
		\bigl(\|\phi_t\|_{H^1}+\|u\|_{H^2}\|\phi\|_{H^3}\bigr)
		+C\|\mu\|_{L^2}
		\le C.
	\end{aligned}
	\]
	This proves \eqref{endpointphasebound}.
\end{proof}

With Lemmas~\ref{lem_basicbound}--\ref{endpointphase} at hand, we are now in a position to prove Theorem~\ref{main}.

\noindent{\it\bfseries Proof of Theorem~\ref{main}.}
	Suppose, to the contrary, that $T^*<\infty$ and
	\eqref{criterion} fails, so that \eqref{finite} holds. The a priori estimates obtained in Lemmas~\ref{lem_basicbound}--\ref{endpointphase} ensure that
	the terminal data
	\[
	(\rho_*,u_*,\phi_*,\mu_*)
	:=\lim_{t\to T^*}(\rho,u,\phi,\mu)(t)
	\]
	are well defined and satisfy the boundary conditions
	\eqref{boundary} and the initial regularity requirements
	\eqref{data}.
	
	It remains to verify the compatibility conditions.
	Choose regular times $t_n\to T^*$ at which the equations and
	the preceding estimates hold. Passing to a subsequence, we have
	\[
	\sqrt{\rho(t_n)}\,\dot u(t_n)\rightharpoonup g_*
	\quad\text{in }L^2,
	\qquad
	\dot\phi(t_n)\rightharpoonup h_*
	\quad\text{in }H^1
	\]
	for some $g_*\in L^2$ and $h_*\in H^1$.
	Then, passing to the limit in \eqref{momentum}--\eqref{chemical} gives
	\begin{align*}
		\mathcal L u_*-\nabla\rho_*^\gamma
		-(\Delta\phi_*)\nabla\phi_*
		&=\sqrt{\rho_*}\,g_*,\\
		\Delta\mu_*&=\rho_*h_*,\\
		\rho_*\mu_*&=-\Delta\phi_*+\rho_*F(\phi_*).
	\end{align*}
	Moreover, the Neumann condition for $\mu_*$ also gives
	\[
	\int_\Omega\rho_*h_*\dd
	=\int_\Omega\Delta\mu_*\dd=0.
	\]
Hence, $(\rho_*,u_*,\phi_*,\mu_*)$ satisfies the hypotheses
of \cite[Theorem~1.1]{LYZ} and the strong solution can be extended beyond $T^*$. This contradicts the maximality of $T^*$ and proves \eqref{criterion}.
	
	Now, it remains to prove \eqref{criterion_2}. Suppose, to the contrary, that \eqref{criterion_2} fails. Then there exists a constant $M_0>0$ such that
	\begin{equation}\label{finite2}
	\lim_{T\to T^*} (\|\operatorname{div}u\|_{L^1(0,T;L^\infty)}
	+\|\sqrt\rho\,u\|_{L^s(0,T;L^r)})\le M_0 < \infty.
	\end{equation}
	Let $X(t;x)$ denote the flow of $u$ with $X(0;x)=x$.
	Integrating \eqref{mass} along the flow gives
	\[
	\rho(X(t;x),t)
	=\rho_0(x)\exp\left(
	-\int_0^t \operatorname{div}u(X(\sigma;x),\sigma)
	\,\mathrm{d}\sigma
	\right).
	\]
	Consequently,
	\begin{equation}\label{density-transport-bound}
		\bigl(\inf_\Omega\rho_0\bigr)
		e^{-\int_0^t\|\operatorname{div}u\|_{L^\infty}\dt}
		\le \rho(x,t)
		\le \|\rho_0\|_{L^\infty}
		e^{\int_0^t\|\operatorname{div}u\|_{L^\infty}\dt}
	\end{equation}
	for $t<T^*$ and almost every $x\in\Omega$.
	In particular, by \eqref{finite2}, it holds
	\[
	\operatorname*{ess\,sup}_{0<t<T} \|\rho\|_{L^\infty} < C,\qquad 0<T<T^*.
	\]
	This, together with \eqref{finite2},
	contradicts \eqref{criterion}. Thus we
	finish the proof of Theorem~\ref{main}.

\section{Proof of Corollary~\ref{cor-deformation}}
\label{ProofDeformation}
\begin{proof}
	Suppose, to the contrary, that $T^*<\infty$ and
	\begin{equation}\label{bkm-finite}
		\int_0^{T^*}\|\mathcal D(u)\|_{L^\infty}\dt<\infty.
	\end{equation}
	Since $|\operatorname{div}u|\le\sqrt3|\mathcal D(u)|$,
	\eqref{density-transport-bound} gives
	\begin{equation}\label{bkm-density}
		0\le\rho(x,t)\le\|\rho_0\|_{L^\infty}
		\exp\left(\sqrt3\int_0^t\|\mathcal D(u)\|_{L^\infty}\,\mathrm ds\right)
		\le C,\qquad t<T^*.
	\end{equation}
	With \eqref{bkm-density} at hand, it remains to show that
	$\sqrt{\rho}\,u\in L^4(0,T^*;L^6)$ in order to apply
	Theorem~\ref{main} with $(s,r)=(4,6)$.
	By \eqref{bkm-density} and Sobolev's inequality, we have
	\begin{equation}\label{bkm-condition}
	\int_0^{T^*}\|\sqrt\rho u\|_{L^6}^4\dt
	\le C\left(\esssup_{0<t<T^*}\|\nabla u\|_{L^2}^2\right)\int_0^{T^*}\|\nabla u\|_{L^2}^2\dt.
	\end{equation}
	In view of \eqref{basicbounds}, it therefore suffices to bound $\|\nabla u\|_{L^2}$ uniformly in time.

	 Testing \eqref{momentum} with $\dot u$ and integrating by parts,
	 we obtain
	\begin{equation}\label{bkm-momentum-test}
		\begin{aligned}
			&\frac{\mathrm d}{\mathrm dt}
			\left(\frac{\lambda}{2}\|\nabla u\|_{L^2}^2
			+\frac{\lambda+\eta}{2}\|\operatorname{div}u\|_{L^2}^2
			-\int_\Omega p\operatorname{div}u\dd\right)
			+\|\sqrt{\rho}\,\dot u\|_{L^2}^2 \\
			&\quad= \int_\Omega p\left((\gamma-1)(\operatorname{div}u)^2
			+\partial_i u_j\,\partial_j u_i\right)\dd
			-\lambda\int_\Omega
			\partial_k u_i\,\partial_k u_j\,\partial_j u_i\dd \\
			&\qquad
			+\int_\Omega \operatorname{div}u
			\left[\frac{\lambda}{2}|\nabla u|^2
			+\frac{\lambda+\eta}{2}(\operatorname{div}u)^2
			-(\lambda+\eta)\partial_i u_j\,\partial_j u_i\right]\dd \\
			&\qquad
			+\int_\Omega \rho(\mu-F(\phi))\,\partial_i\phi\,\dot u_i\dd \\
			&\quad=: \sum_{i=1}^{4}G_i,
		\end{aligned}
	\end{equation}
	where we used $p_t+u\cdot\nabla p+\gamma p\operatorname{div}u=0$. By \eqref{bkm-density}, $p$ is uniformly bounded. Hence
	\[
	|G_1|
	\le C\|p\|_{L^\infty}\|\nabla u\|_{L^2}^2
	\le C\|\nabla u\|_{L^2}^2.
	\]
	For $G_2$, symmetry in $j$ and $k$ gives
	\[
	\sum_{i,j,k}\partial_k u_i\,\partial_k u_j\,\partial_j u_i
	=\sum_{i,j,k}\partial_k u_i\,\partial_j u_i\,\mathcal D_{jk}(u).
	\]
	Using this identity for $G_2$ and
	$|\operatorname{div}u|\le\sqrt{3}\,|\mathcal D(u)|$ for $G_3$,
	we obtain
	\[
	|G_2|+|G_3|
	\le C\|\mathcal D(u)\|_{L^\infty}\|\nabla u\|_{L^2}^2.
	\]
	To estimate $G_4$, we use \eqref{bkm-density} and H\"older's
	inequality to write
	\[
	|G_4|
	\le C\|\mu-F(\phi)\|_{L^6}\|\nabla\phi\|_{L^3}
	\|\sqrt{\rho}\,\dot u\|_{L^2}.
	\]
	As in the derivation of
	\eqref{phiH2}, \eqref{phign} and \eqref{Fbound}, it follows from  \eqref{basicbounds}, \eqref{muH1}, and \eqref{bkm-density} that
	\begin{equation}\label{bkm-phase-bounds}
		\begin{aligned}
			\|\mu\|_{H^1}+\|\phi\|_{H^2}+\|\mu-F(\phi)\|_{H^1}
			&\le C\bigl(1+\|\nabla\mu\|_{L^2}\bigr), \\
			\|\phi\|_{L^\infty}+\|\nabla\phi\|_{L^3}
			&\le C\bigl(1+\|\nabla\mu\|_{L^2}\bigr)^{1/2}.
		\end{aligned}
	\end{equation}
	Hence, by Young's inequality,
	\[
	|G_4|
	\le \frac12\|\sqrt{\rho}\,\dot u\|_{L^2}^2
	+C\bigl(1+\|\nabla\mu\|_{L^2}^2\bigr)^{3/2}.
	\]
	Substituting the estimates for $G_1,\ldots,G_4$ into
	\eqref{bkm-momentum-test} yields
	\begin{equation}\label{bkm-fluid}
		\begin{aligned}
			&\frac{\mathrm d}{\mathrm dt}
			\left(\frac{\lambda}{2}\|\nabla u\|_{L^2}^2
			+\frac{\lambda+\eta}{2}\|\operatorname{div}u\|_{L^2}^2
			-\int_\Omega p\operatorname{div}u\dd\right)
			+\frac12\|\sqrt{\rho}\,\dot u\|_{L^2}^2 \\
			&\quad\le C\bigl(1+\|\mathcal D(u)\|_{L^\infty}\bigr)
			\|\nabla u\|_{L^2}^2
			+C\bigl(1+\|\nabla\mu\|_{L^2}^2\bigr)^{3/2}.
		\end{aligned}
	\end{equation}
	
	Now, testing \eqref{phase} with $\mu_t$ and the time derivative of
	\eqref{chemical} with $\phi_t$ yields \eqref{Qidentity}. Adding this identity to \eqref{bkm-fluid}, we obtain
	\begin{equation}\label{bkm-total-ineq}
		\begin{aligned}
			&\frac{\mathrm d}{\mathrm dt}\mathcal E_D(t)
			+\frac12\|\sqrt{\rho}\,\dot u\|_{L^2}^2
			+\|\nabla\phi_t\|_{L^2}^2 \\
			&\quad\le C\bigl(1+\|\mathcal D(u)\|_{L^\infty}\bigr)
			\|\nabla u\|_{L^2}^2
			+C\bigl(1+\|\nabla\mu\|_{L^2}^2\bigr)^{3/2}
			+\sum_{i=1}^{3}J_i ,
		\end{aligned}
	\end{equation}
	where $J_i$ are defined  in \eqref{Qidentity} and
	\[
	\begin{aligned}
		\mathcal E_D(t)
		:={}&\frac{\lambda}{2}\|\nabla u\|_{L^2}^2
		+\frac{\lambda+\eta}{2}\|\operatorname{div}u\|_{L^2}^2
		+\frac12\|\nabla\mu\|_{L^2}^2 \\
		&-\int_\Omega p\operatorname{div}u\dd
		+\int_\Omega\rho u\cdot\nabla\phi\,\mu\dd+C_0 .
	\end{aligned}
	\]
	
	We now estimate the terms on the right-hand side of
	\eqref{bkm-total-ineq}. To begin with, we claim that there exists a constant $C_0$ such that
	$\mathcal E_D\ge1$ and
	\begin{equation}\label{bkm-equivalence}
		c\bigl(1+\|\nabla u\|_{L^2}^2+\|\nabla\mu\|_{L^2}^2\bigr)
		\le \mathcal E_D
		\le C\bigl(1+\|\nabla u\|_{L^2}^2+\|\nabla\mu\|_{L^2}^2\bigr).
	\end{equation}
	Consequently, this gives the following bound for the first two terms in \eqref{bkm-total-ineq}:
	\[
	\begin{aligned}
		\bigl(1+\|\mathcal D(u)\|_{L^\infty}\bigr)\|\nabla u\|_{L^2}^2
		+\bigl(1+\|\nabla\mu\|_{L^2}^2\bigr)^{3/2} \le C\bigl(1+\|\mathcal D(u)\|_{L^\infty}\bigr)\mathcal E_D
		+C\mathcal E_D^{3/2}.
	\end{aligned}
	\]
	To verify \eqref{bkm-equivalence}, we use \eqref{basicbounds},
	\eqref{bkm-density}, and interpolation to obtain
	\[
	\|\rho u\|_{L^3}
	\le \|\rho u\|_{L^2}^{1/2}\|\rho u\|_{L^6}^{1/2}
	\le C\|\nabla u\|_{L^2}^{1/2}.
	\]
	Together with \eqref{bkm-phase-bounds} and the uniform bound on $p$,
	this gives
	\begin{align*}
		\left|\int_\Omega\rho u\cdot\nabla\phi\,\mu\dd\right|
		&\le \|\rho u\|_{L^3}\|\nabla\phi\|_{L^2}\|\mu\|_{L^6} \\
		&\le C\|\nabla u\|_{L^2}^{1/2}
		\bigl(1+\|\nabla\mu\|_{L^2}\bigr) \\
		&\le \varepsilon\bigl(\|\nabla u\|_{L^2}^2
		+\|\nabla\mu\|_{L^2}^2\bigr)+C_\varepsilon, \\
		\left|\int_\Omega p\operatorname{div}u\dd\right|
		&\le \varepsilon\|\nabla u\|_{L^2}^2+C_\varepsilon.
	\end{align*}
	Then, choosing $\varepsilon$ sufficiently small and then $C_0$ sufficiently
	large yields \eqref{bkm-equivalence} and ensures that $\mathcal E_D\ge1$.
	
	 It remains to estimate $J_1,J_2,J_3$.
	For $J_1$ and $J_2$, arguing as in the proof of Lemma~\ref{coupledlow},
	we obtain from \eqref{zmean}, \eqref{bkm-phase-bounds}, and \eqref{bkm-equivalence} that
	\begin{align*}
		|J_1|
		&=\left|\int_\Omega\rho u\cdot
		\nabla\bigl((\mu-F(\phi))\phi_t\bigr)\dd\right| \\
		&\le C\|u\|_{L^6}\|\mu-F(\phi)\|_{H^1}\|\phi_t\|_{H^1} \\
		&\le C\mathcal E_D\bigl(1+\|\nabla\phi_t\|_{L^2}\bigr)
		\le \varepsilon\|\nabla\phi_t\|_{L^2}^2
		+C_\varepsilon\mathcal E_D^2,
	\end{align*}
	and
	\begin{align*}
		J_2
		&\le \|\nabla\mu\|_{L^2}\|\nabla\phi_t\|_{L^2}
		+C\|u\|_{L^6}\|\nabla\phi\|_{L^2}\|\phi_t\|_{L^3} \\
		&\le \varepsilon\|\nabla\phi_t\|_{L^2}^2
		+C_\varepsilon\mathcal E_D.
	\end{align*}
	As for $J_3$, using \eqref{mass} and $u_t=\dot u-u\cdot\nabla u$,
	we obtain
	\begin{align*}
		J_3
		=\int_\Omega\rho\dot u\cdot\nabla\phi\,\mu\dd
		+\int_\Omega\rho u\cdot\nabla\phi_t\,\mu\dd
		+\int_\Omega\rho u_j u_k
		\bigl(\partial_{jk}\phi\,\mu
		+\partial_k\phi\,\partial_j\mu\bigr)\dd .
	\end{align*}
	By \eqref{bkm-phase-bounds} and \eqref{bkm-equivalence},
	\[
	\|\mu\|_{L^6}+\|\phi\|_{H^2}\le C\mathcal E_D^{1/2},
	\qquad
	\|\nabla\phi\|_{L^3}\le C\mathcal E_D^{1/4}.
	\]
	Thus H\"older's and Young's inequalities give
	\begin{align*}
		|J_3|
		&\le C\|\sqrt{\rho}\,\dot u\|_{L^2}
		\|\nabla\phi\|_{L^3}\|\mu\|_{L^6}
		+C\|u\|_{L^6}\|\nabla\phi_t\|_{L^2}\|\mu\|_{L^3} \\
		&\quad
		+C\|u\|_{L^6}^2
		\bigl(\|\nabla^2\phi\|_{L^2}\|\mu\|_{L^6}
		+\|\nabla\phi\|_{L^6}\|\nabla\mu\|_{L^2}\bigr) \\
		&\le \delta\|\sqrt{\rho}\,\dot u\|_{L^2}^2
		+\varepsilon\|\nabla\phi_t\|_{L^2}^2
		+C_{\delta,\varepsilon}\mathcal E_D^2 .
	\end{align*}
	Substituting the estimates for $J_1,J_2,J_3$ into
	\eqref{bkm-total-ineq}, choosing $\delta=\frac14$ and
	$\varepsilon=\frac16$, we obtain
	\begin{equation}\label{bkm-gronwall}
		\begin{aligned}
			\frac{\mathrm d}{\mathrm dt}\mathcal E_D(t)
			+\frac14\|\sqrt{\rho}\,\dot u\|_{L^2}^2
			+\frac12\|\nabla\phi_t\|_{L^2}^2
			\le C\bigl(\|\mathcal D(u)\|_{L^\infty}
			+\mathcal E_D(t)\bigr)\mathcal E_D(t),
		\end{aligned}
	\end{equation}
	where we used \eqref{bkm-equivalence} and $\mathcal E_D\ge1$.
	By \eqref{basicbounds}, \eqref{bkm-equivalence}, and $T^*<\infty$,
	we have $\mathcal E_D\in L^1(0,T^*)$. Thus \eqref{bkm-finite}
	gives
	\[
	\int_0^{T^*}
	\bigl(\|\mathcal D(u)\|_{L^\infty}+\mathcal E_D(t)\bigr)\dt
	\le C.
	\]
	Applying Gronwall's inequality to \eqref{bkm-gronwall} and then
	integrating the same inequality, we obtain
	\begin{equation}\label{bkm-low-bound}
		\begin{aligned}
			\esssup_{0<t<T^*}\left(\|\nabla u\|_{L^2}^2
			+\|\nabla\mu\|_{L^2}^2\right)
		+\int_0^{T^*}\left(\|\sqrt\rho\dot u\|_{L^2}^2
			+\|\nabla\phi_t\|_{L^2}^2\right)\dt\le C.
		\end{aligned}
	\end{equation}
	By \eqref{bkm-condition} and \eqref{bkm-low-bound},
	$\sqrt{\rho}\,u\in L^4(0,T^*;L^6)$. Together with
	\eqref{bkm-density}, this contradicts \eqref{criterion} in Theorem \ref{main} for
	$(s,r)=(4,6)$ and proves \eqref{criterion-deformation}.
	The assertion for $\nabla u$ follows from the pointwise bound
	$|\mathcal D(u)|\le|\nabla u|$.
\end{proof}

\section{Proof of Corollary \ref{cor-density-divergence}}
\label{ProofMain2}

\subsection{Proof of part~(i) of Corollary~\ref{cor-density-divergence}}

\begin{proof}
	We first prove \eqref{criterion_B2}. Suppose, to the contrary,
	that $\rho$ is uniformly bounded on $\Omega\times(0,T^*)$. It remains to show that
	$\sqrt{\rho}\,u\in L^3(0,T^*;L^9)$ in order to apply
	Theorem~\ref{main} with $(s,r)=(3,9)$.
	Testing \eqref{momentum} with $3|u|u$ and integrating by parts,
	we obtain
	\begin{equation}\label{cubic-moment-test}
		\begin{aligned}
			\frac{\mathrm d}{\mathrm dt}\int_\Omega\rho|u|^3\dd
			+\int_\Omega\mathcal V\dd
			&=3\int_\Omega p\operatorname{div}(|u|u)\dd
			+3\int_\Omega\rho(\mu-F(\phi))\nabla\phi\cdot |u|u\dd\\
			&:=L_1+L_2,
		\end{aligned}
	\end{equation}
	where
	\begin{align*}
		\mathcal V
		=3|u|\Bigl(
		\lambda|\nabla u|^2+\lambda|\nabla|u||^2
		+(\lambda+\eta)(\operatorname{div}u)^2\Bigr)
		+3(\lambda+\eta)(\operatorname{div}u)
		u\cdot\nabla|u|.
	\end{align*}
	
	For $L_1$, the density upper bound and $\gamma>1$ give
	$p\le C\sqrt{\rho}$. By Young's inequality, conservation of mass,
	and \eqref{basicbounds}, we have
	\begin{equation}\label{est_p}
		\begin{aligned}
			|L_1|
			&\le C\int_\Omega p|u||\nabla u|\dd \\
			&\le \varepsilon\int_\Omega |u||\nabla u|^2\dd
			+C_\varepsilon\int_\Omega\rho|u|\dd \\
			&\le \varepsilon\int_\Omega |u||\nabla u|^2\dd+C_\varepsilon.
		\end{aligned}
	\end{equation}
	For $L_2$, H\"older's inequality gives
	\[
	|L_2|
	\le C\|\mu-F(\phi)\|_{L^6}\|\nabla\phi\|_{L^2}
	\|\rho|u|^{1/2}\|_{L^6}\||u|^{3/2}\|_{L^6}.
	\]
	By the density upper bound and Sobolev's inequality,
	\[
	\|\rho|u|^{1/2}\|_{L^6}
	\le C\left(\int_\Omega\rho|u|^3\dd\right)^{1/6},
	\qquad
	\||u|^{3/2}\|_{L^6}^2
	\le C\int_\Omega |u||\nabla u|^2\dd.
	\]
	Combining these bounds with \eqref{basicbounds} and
	\eqref{bkm-phase-bounds}, we obtain
	\begin{align*}
		|L_2|
		&\le C\bigl(1+\|\nabla\mu\|_{L^2}\bigr)
		\left(\int_\Omega\rho|u|^3\dd\right)^{1/6}
		\left(\int_\Omega |u||\nabla u|^2\dd\right)^{1/2} \\
		&\le \varepsilon\int_\Omega |u||\nabla u|^2\dd
		+C_\varepsilon\bigl(1+\|\nabla\mu\|_{L^2}^2\bigr)
		\left(1+\int_\Omega\rho|u|^3\dd\right).
	\end{align*}
	
	We next show that $\mathcal V$ controls $|u||\nabla u|^2$ under
	\eqref{assumption_visco}. Set $k=\lambda+\eta$. The physical
	viscosity conditions imply
	\[
	\lambda>0,\qquad k\ge\frac{\lambda}{3}>0.
	\]
	At a point where $u\ne0$, choose an orthonormal basis whose
	first vector is $u/|u|$, and express both the spatial and
	velocity components in this basis. Denote the resulting
	velocity-gradient matrix by $M=(M_{ij})$, with
	$M_{ij}=\partial_j u_i$ in these coordinates.
	Orthogonal invariance gives
	\[
	|M|=|\nabla u|,
	\qquad \operatorname{tr}M=\operatorname{div}u.
	\]
	Moreover, the chain rule yields
	\[
	|\nabla|u||^2=\sum_{j=1}^3M_{1j}^2,
	\qquad
	\frac{u}{|u|}\cdot\nabla|u|=M_{11}.
	\]
	Consequently, the viscous density $\mathcal V$ has the exact representation
	\begin{equation}\label{cubic-viscous-form}
		\frac{\mathcal V}{3|u|}
		=
		\lambda|M|^2+\lambda\sum_{j=1}^3M_{1j}^2
		+k(\operatorname{tr}M)^2
		+kM_{11}\operatorname{tr}M.
	\end{equation}
	To analyze this quadratic form, introduce
	\[
	a=M_{11},\qquad
	b=\frac{M_{22}+M_{33}}{\sqrt2},\qquad
	d=\frac{M_{22}-M_{33}}{\sqrt2}.
	\]
	Then
	\[
	\operatorname{tr}M=a+\sqrt2\,b,
	\qquad
	|M|^2=a^2+b^2+d^2+\sum_{i\ne j}M_{ij}^2.
	\]
	Substituting these identities into
	\eqref{cubic-viscous-form}, we obtain
	\begin{equation}\label{cubic-viscous-decomposition}
		\begin{aligned}
			\frac{\mathcal V}{3|u|}
			={}&(2\lambda+2k)a^2
			+3\sqrt2\,k\,ab
			+(\lambda+2k)b^2+\lambda d^2\\
			&+\lambda\sum_{i\ne j}M_{ij}^2
			+\lambda(M_{12}^2+M_{13}^2).
		\end{aligned}
	\end{equation}
	The quadratic form in $(a,b)$ corresponds to the symmetric
	matrix
	\[
	B=
	\begin{pmatrix}
		2\lambda+2k & 3k/\sqrt2\\
		3k/\sqrt2 & \lambda+2k
	\end{pmatrix}.
	\]
	Its smaller eigenvalue is
	\[
	\beta_-=
	\frac{3\lambda+4k-\sqrt{\lambda^2+18k^2}}{2}.
	\]
	Since $\operatorname{tr}B=3\lambda+4k>0$, the matrix $B$
	is positive definite if and only if
	\[
	\det B
	=(2\lambda+2k)(\lambda+2k)-\frac92k^2
	=2\lambda^2+6\lambda k-\frac12k^2>0.
	\]
	Under $k\ge\lambda/3$, this condition is equivalent to
	\[
	k<(6+2\sqrt{10})\lambda,
	\]
	or, equivalently,
	\[
	\eta<(5+2\sqrt{10})\lambda.
	\]
	Thus \eqref{assumption_visco} ensures that
	\[
	c_*:=
	\min\left\{
	\lambda,\,
	\frac{3\lambda+4k-\sqrt{\lambda^2+18k^2}}{2}
	\right\}>0.
	\]
	It follows from \eqref{cubic-viscous-decomposition} that
	\[
	\frac{\mathcal V}{3|u|}
	\ge c_*
	\left(a^2+b^2+d^2+\sum_{i\ne j}M_{ij}^2\right)
	=c_*|\nabla u|^2.
	\]
	Hence
	\begin{equation}\label{cubic-viscous-coercivity}
		\mathcal V\ge3c_*|u||\nabla u|^2.
	\end{equation}
	On the set $\{u=0\}$, both sides of
	\eqref{cubic-viscous-coercivity} vanish, so the inequality
	holds almost everywhere in $\Omega$.
	
	
 Substituting the estimates for $L_1$ and $L_2$ into
 \eqref{cubic-moment-test}, using \eqref{cubic-viscous-coercivity},
 and taking $\varepsilon=3c_*/4$, we obtain
 \[
 \frac{\mathrm d}{\mathrm dt}\int_\Omega\rho|u|^3\dd
 +\frac{3c_*}{2}\int_\Omega |u||\nabla u|^2\dd
 \le C\bigl(1+\|\nabla\mu\|_{L^2}^2\bigr)
 \left(1+\int_\Omega\rho|u|^3\dd\right).
 \]
 By \eqref{basicbounds}, the coefficient on the right-hand side is
 integrable on $(0,T^*)$. Gronwall's inequality then gives
 \begin{equation}\label{third-moment-bound}
 	\operatorname*{ess\,sup}_{0<t<T^*}\int_\Omega\rho|u|^3\dd
 	+\int_0^{T^*}\int_\Omega |u||\nabla u|^2\dd\dt
 	\le C.
 \end{equation}
 Since
 \[
 \|\sqrt{\rho}\,u\|_{L^9}^3
 \le C\||u|^{3/2}\|_{L^6}^2
 \le C\int_\Omega |u||\nabla u|^2\dd,
 \]
 it follows that $\sqrt{\rho}\,u\in L^3(0,T^*;L^9)$.
 Together with the density upper bound, this contradicts
 \eqref{criterion} for $(s,r)=(3,9)$ and proves \eqref{criterion_B2}.

 Finally, if \eqref{criterion_B1} fails, then
 \eqref{density-transport-bound} gives a uniform upper bound for
 $\rho$, contradicting \eqref{criterion_B2}. This proves
 \eqref{criterion_B1}.
 \end{proof}

\subsection{Proof of part~(ii) of Corollary~\ref{cor-density-divergence}}

\begin{proof}
	Suppose, to the contrary, that $T^*<\infty$ and \eqref{criterion_B1}
	fails. Since $\inf_\Omega\rho_0>0$, \eqref{density-transport-bound}
	gives
	\[
	0<c\le\rho(x,t)\le C
	\qquad\text{for a.e. }(x,t)\in\Omega\times(0,T^*).
	\]
	To apply \eqref{criterion} with $(s,r)=(8,4)$, we seek a uniform
	bound for $\int_\Omega\rho|u|^4\dd$.
	
	Recall the energy $\mathcal{H}$ defined in \eqref{Hdef}.
	It should be mentioned that the construction of $\mathcal H$ and the estimates
	\eqref{Hcoercivity}--\eqref{forcegrowth} rely only on the density
	upper bound and the basic energy estimate. In particular,
	\[
	\mathcal H\ge1,\qquad
	\int_0^{T^*}\mathcal H(t)\dt\le C.
	\]
	
	We first derive an energy inequality for $\mathcal H$ without
	using the weighted Serrin condition. Testing \eqref{rem} with $2u_{G,t}$ and using \eqref{forcegrowth},
	\eqref{pressuretime}, and Young's inequality, we obtain
	\begin{equation}\label{H1}
		\begin{aligned}
			&\frac{\mathrm{d}}{\mathrm{d}t}
			\left(\lambda\|\nabla u_G\|_{L^2}^2
			+(\lambda+\eta)\|\operatorname{div}u_G\|_{L^2}^2\right)
			+\|\sqrt{\rho}\,u_{G,t}\|_{L^2}^2\\
			&\quad\le
			C\|\sqrt{\rho}\,u\cdot\nabla u\|_{L^2}^2
			+C\mathcal H^{3/2}\\
			&\quad\le
			C\int_\Omega|u|^2|\nabla u|^2\dd
			+C\mathcal H^{3/2}.
		\end{aligned}
	\end{equation}
	Notice that the estimate \eqref{Qinequality} remains valid, since its
	derivation does not use the Serrin condition.
	Adding \eqref{H1} and \eqref{Qinequality}, after choosing $\varepsilon$ small enough, we find
	\begin{equation}\label{H-fourth}
			\frac{\mathrm{d}}{\mathrm{d}t}\mathcal H
			+c\|\sqrt{\rho}\,u_{G,t}\|_{L^2}^2
			+\frac12\|\nabla\phi_t\|_{L^2}^2
			\le C_1\int_\Omega|u|^2|\nabla u|^2\dd+C\mathcal H^2
	\end{equation}
	
	To control the first term on the right-hand side of \eqref{H-fourth},
	we test \eqref{momentum} with $4|u|^2u$.
	Using \eqref{mass} and integrating by parts, we obtain
	\begin{equation}\label{fourth-moment-test}
		\begin{aligned}
			&\frac{\mathrm{d}}{\mathrm{d}t}
			\int_\Omega\rho|u|^4\dd+4\int_\Omega|u|^2\left(
			\lambda|\nabla u|^2+2\lambda\big|\nabla|u|\big|^2
			+(\lambda+\eta)(\operatorname{div}u)^2\right)\dd\\
			=&-8(\lambda+\eta)\int_\Omega
			(\operatorname{div}u)|u|u\cdot\nabla|u|\dd
			+4\int_\Omega p\operatorname{div}(|u|^2u)\dd\\
			&+4\int_\Omega\rho(\mu-F(\phi))
			\nabla\phi\cdot|u|^2u\dd\\
			:=&R_1 +R_2 +R_3.
		\end{aligned}
	\end{equation}
	For $R_1$, the positive density lower bound and \eqref{Hcoercivity} give
	\begin{align*}
		|R_1|
		&\le
		C\|\operatorname{div}u\|_{L^\infty}
		\|u\|_{L^4}^2\|\nabla u\|_{L^2}\\
		&\le
		C\|\operatorname{div}u\|_{L^\infty}
		\left(\int_\Omega\rho|u|^4\dd+\mathcal H\right).
	\end{align*}
	For $R_2$, we use $p\le C\sqrt{\rho}$ as in \eqref{est_p}.
	By Young's inequality and \eqref{basicbounds},
	\begin{align*}
		|R_2|
		&\le C\int_\Omega p|u|^2|\nabla u|\dd\\
		&\le\varepsilon\int_\Omega|u|^2|\nabla u|^2\dd
		+C_\varepsilon\int_\Omega\rho|u|^2\dd\\
		&\le\varepsilon\int_\Omega|u|^2|\nabla u|^2\dd
		+C_\varepsilon.
	\end{align*}
	As for $R_3$,  H\"older's inequality and \eqref{forcegrowth} yield
	\begin{align*}
		|R_3|
		\le
		C\|\rho(\mu-F(\phi))\nabla\phi\|_{L^2}\|u\|_{L^6}^3
		\le C\mathcal H^{3/4}\|u\|_{L^6}^3.
	\end{align*}
	By the interpolation inequality and the density lower bound, one has
	\[
	\|u\|_{L^6}^3
	\le\|u\|_{L^4}^{3/2}\|u\|_{L^{12}}^{3/2}
	\le C\left(\int_\Omega\rho|u|^4\dd\right)^{3/8}
	\|u\|_{L^{12}}^{3/2}.
	\]
	Moreover, Sobolev's inequality applied to $|u|^2$ gives
	\[
	\|u\|_{L^{12}}^4
	=\big\||u|^2\big\|_{L^6}^2
	\le C\big\|\nabla(|u|^2)\big\|_{L^2}^2
	\le C\int_\Omega|u|^2|\nabla u|^2\dd.
	\]
	Therefore, by Young's inequality,
	\begin{align*}
		|R_3|
		&\le
		C\mathcal H^{3/4}
		\left(\int_\Omega\rho|u|^4\dd\right)^{3/8}
		\left(\int_\Omega|u|^2|\nabla u|^2\dd\right)^{3/8}\\
		&\le
		\varepsilon\int_\Omega|u|^2|\nabla u|^2\dd
		+C_\varepsilon\mathcal H^{6/5}
		\left(\int_\Omega\rho|u|^4\dd\right)^{3/5}\\
		&\le
		\varepsilon\int_\Omega|u|^2|\nabla u|^2\dd
		+C_\varepsilon\mathcal H
		\left(\mathcal H+\int_\Omega\rho|u|^4\dd\right),
	\end{align*}
	where the last inequality follows from $\mathcal H\ge1$ and the fact that
	\[
	\mathcal H^{1/5}
	\left(\int_\Omega\rho|u|^4\dd\right)^{3/5}
	\le\left(\mathcal H+\int_\Omega\rho|u|^4\dd\right)^{4/5}
	\le\mathcal H+\int_\Omega\rho|u|^4\dd.
	\]
	
	Substituting the estimates for $R_1,R_2,R_3$ into
	\eqref{fourth-moment-test} and taking $\varepsilon$
	sufficiently small, we obtain, for some $c_0>0$,
	\begin{equation}\label{fourth-moment-inequality}
		\begin{aligned}
			\frac{\mathrm{d}}{\mathrm{d}t}
			\int_\Omega\rho|u|^4\dd
			+c_0\int_\Omega|u|^2|\nabla u|^2\dd \le
			C\left(1+\|\operatorname{div}u\|_{L^\infty}+\mathcal H\right)
			\left(\int_\Omega\rho|u|^4\dd+\mathcal H\right).
		\end{aligned}
	\end{equation}
	Fix $\delta>0$ sufficiently small such that $\delta C_1\le c_0/2$.
	Adding $\delta$ times \eqref{H-fourth} to
	\eqref{fourth-moment-inequality}, we arrive at
	\[
		\frac{\mathrm d}{\mathrm dt}
		\left(\int_\Omega\rho|u|^4\dd+\delta\mathcal H\right)
		+\frac{c_0}{2}\int_\Omega |u|^2|\nabla u|^2\dd
		\le C_\delta
		\bigl(\|\operatorname{div}u\|_{L^\infty}+\mathcal H\bigr)
		\left(\int_\Omega\rho|u|^4\dd+\delta\mathcal H\right).
	\]
	Since
	\eqref{criterion_B1} fails and
	$\mathcal H\in L^1(0,T^*)$, the coefficient on the right belongs to $L^1(0,T^*)$.
	We conclude from Gronwall's inequality that
	\[
	\operatorname*{ess\,sup}_{0<t<T^*}
	\left(\int_\Omega\rho|u|^4\dd+\mathcal H(t)\right)
	+\int_0^{T^*}\int_\Omega|u|^2|\nabla u|^2\dd\dt
	\le C.
	\]
	
	Finally, the density upper bound gives
	\[
	\|\sqrt{\rho}\,u\|_{L^4}^4
	=\int_\Omega\rho^2|u|^4\dd
	\le C\int_\Omega\rho|u|^4\dd.
	\]
	Thus $\sqrt{\rho}\,u\in L^\infty(0,T^*;L^4)$. Since
	$T^*<\infty$, we also have $\sqrt{\rho}\,u\in L^8(0,T^*;L^4)$.
	This, together with the density upper bound, contradicts
	\eqref{criterion} for $(s,r)=(8,4)$ and proves \eqref{criterion_B1}.
\end{proof}

\appendix
\section{Justification of the highest phase energy identities}
\label{app-phase}

In this appendix, we justify \eqref{limitenergy1} and \eqref{limitenergy2}
by forward time differences. Fix $[\tau,T]\subset(0,T^*)$. For $0<h<T^*-T$, set
\[
D_hf(t)=\frac{f(t+h)-f(t)}{h}.
\]
Applying $D_h$ to \eqref{phase} and \eqref{chemical} gives
\begin{align}
	&\rho(t+h)\partial_tD_h\phi
	+(D_h\rho)\phi_t+D_h(\rho u\cdot\nabla\phi)
	=\Delta D_h\mu,
	\label{diffphase}\\
	&\rho(t+h)D_h\mu
	=-\Delta D_h\phi-(D_h\rho)(\mu-F(\phi))
	+\rho(t+h)D_hF(\phi).
	\label{diffchemical}
\end{align}
Testing \eqref{diffphase} with $D_h\mu$ and \eqref{diffchemical}
with $\partial_tD_h\phi$, respectively, and integrating by parts
in space, we obtain
\begin{align}
	&\int_\Omega\rho(t+h)\,\partial_tD_h\phi\,D_h\mu\dd
	+\|\nabla D_h\mu\|_{L^2}^2 \notag\\
	&\qquad
	=-\int_\Omega(D_h\rho)\phi_tD_h\mu\dd
	-\int_\Omega D_h(\rho u\cdot\nabla\phi)D_h\mu\dd ,
	\label{diffphase-test-mu}\\
	&\int_\Omega\rho(t+h)\,D_h\mu\,\partial_tD_h\phi\dd
	=\frac12\frac{\mathrm d}{\mathrm dt}
	\|\nabla D_h\phi\|_{L^2}^2 \notag\\
	&\qquad
	-\int_\Omega(D_h\rho)(\mu-F(\phi))\partial_tD_h\phi\dd
	+\int_\Omega\rho(t+h)D_hF(\phi)\,\partial_tD_h\phi\dd .
	\label{diffchemical-test-phi}
\end{align}
Substituting \eqref{diffchemical-test-phi} into
\eqref{diffphase-test-mu} gives
\begin{align*}
	&\frac12\frac{\mathrm d}{\mathrm dt}\|\nabla D_h\phi\|_{L^2}^2
	+\|\nabla D_h\mu\|_{L^2}^2 \\
	&\quad=-\int_\Omega(D_h\rho)\phi_tD_h\mu\dd
	-\int_\Omega D_h(\rho u\cdot\nabla\phi)D_h\mu\dd \\
	&\qquad
	+\int_\Omega(D_h\rho)(\mu-F(\phi))\partial_tD_h\phi\dd
	-\int_\Omega\rho(t+h)D_hF(\phi)\,\partial_tD_h\phi\dd .
\end{align*}
Writing $D_hF(\phi)=a_hD_h\phi$, where
\begin{equation}\label{ah}
a_h=\phi(t+h)^2+\phi(t+h)\phi(t)+\phi(t)^2-1,
\end{equation}
and integrating the last two terms by parts in time, we obtain
\begin{equation}\label{diff-energy-one}
	\begin{aligned}
		&\frac{\mathrm d}{\mathrm dt}
		\left(
		\frac12\|\nabla D_h\phi\|_{L^2}^2
		-\int_\Omega(D_h\rho)(\mu-F(\phi))D_h\phi\dd
		+\frac12\int_\Omega\rho(t+h)a_h|D_h\phi|^2\dd
		\right)
		+\|\nabla D_h\mu\|_{L^2}^2 \\
		&\quad=-\int_\Omega(D_h\rho)\phi_tD_h\mu\dd
		-\int_\Omega D_h(\rho u\cdot\nabla\phi)D_h\mu\dd \\
		&\qquad
		-\langle D_h\rho_t,(\mu-F(\phi))D_h\phi\rangle
		-\int_\Omega(D_h\rho)
		\bigl(\mu_t-F'(\phi)\phi_t\bigr)D_h\phi\dd \\
		&\qquad
		+\frac12\int_\Omega
		\partial_t\bigl(\rho(t+h)a_h\bigr)|D_h\phi|^2\dd .
	\end{aligned}
\end{equation}
This gives the time-difference identity for $E_1$.
For $E_2$, testing \eqref{diffphase} with $D_h\phi$ and using
\eqref{diffchemical} to replace $\Delta D_h\phi$, we obtain
\begin{equation}\label{diff-energy-two}
	\begin{aligned}
		&\frac12\frac{\mathrm d}{\mathrm dt}
		\int_\Omega\rho(t+h)|D_h\phi|^2\dd
		+\int_\Omega\rho(t+h)|D_h\mu|^2\dd \\
		&\quad=\frac12\int_\Omega\rho_t(t+h)|D_h\phi|^2\dd
		-\int_\Omega(D_h\rho)\phi_tD_h\phi\dd
		-\int_\Omega D_h(\rho u\cdot\nabla\phi)D_h\phi\dd \\
		&\qquad
		-\int_\Omega(D_h\rho)(\mu-F(\phi))D_h\mu\dd
		+\int_\Omega\rho(t+h)a_hD_h\phi\,D_h\mu\dd .
	\end{aligned}
\end{equation}
 For fixed $h$, the local strong regularity justifies
these tests, and the boundary terms vanish by the Neumann conditions.

We first pass to the limit in the term containing $D_h\rho_t$.
By Lemma~\ref{phase-preparation},
\[
D_h\rho_t
=\frac1h\int_t^{t+h}\rho_{tt}(s)\,\mathrm ds
\longrightarrow \rho_{tt}
\quad\text{in }L^2(\tau,T;(H^1)^*).
\]
Since $\mu-F(\phi)\in L^\infty(\tau,T;H^2)$ and
$D_h\phi\to\phi_t$ in $L^2(\tau,T;H^1)$, the product estimate
\[
\|(\mu-F(\phi))(D_h\phi-\phi_t)\|_{H^1}
\le C\|\mu-F(\phi)\|_{H^2}\|D_h\phi-\phi_t\|_{H^1}
\]
gives
\[
(\mu-F(\phi))D_h\phi\longrightarrow(\mu-F(\phi))\phi_t
\quad\text{in }L^2(\tau,T;H^1).
\]
It follows that
\[
\int_\tau^T
\langle D_h\rho_t,(\mu-F(\phi))D_h\phi\rangle\dt
\longrightarrow
\int_\tau^T
\langle\rho_{tt},(\mu-F(\phi))\phi_t\rangle\dt .
\]

For the remaining terms, the local regularity and \eqref{btbound}
give
\[
\begin{aligned}
	D_h\phi&\to\phi_t,\qquad D_h\mu\to\mu_t
	&&\text{in }L^2(\tau,T;H^1),\\
	D_h\rho&\to\rho_t
	&&\text{in }L^2(\tau,T;L^q),\\
	D_h(\rho u\cdot\nabla\phi)&\to\partial_t(\rho u\cdot\nabla\phi)
	&&\text{in }L^2(\tau,T;L^2).
\end{aligned}
\]
By \eqref{phase-preparation-bound},
\[
\|\rho(\cdot+h)-\rho\|_{L^\infty(\tau,T;L^q)}\le Ch,
\]
and continuity of time translations gives
$\rho_t(\cdot+h)\to\rho_t$ in $L^2(\tau,T;L^q)$. Moreover,
$D_h\phi$ is uniformly bounded in $L^\infty(\tau,T;H^1)$ for
all sufficiently small $h$. Hence
\[
|D_h\phi|^2\longrightarrow|\phi_t|^2
\quad\text{in }L^2(\tau,T;L^3).
\]
By \eqref{class-phi}, for all sufficiently small $h>0$,
\[
\|\phi(t+h)-\phi(t)\|_{H^1}\le Ch,
\qquad
\|\phi(t+h)-\phi(t)\|_{H^3}\le C
\]
for almost every $t\in(\tau,T)$. Interpolation therefore gives
\[
\|\phi(\cdot+h)-\phi\|_{L^\infty(\tau,T;H^2)}
\le Ch^{1/2}.
\]
The formula \eqref{ah} for $a_h$ then yields
\[
a_h\to F'(\phi)
\quad\text{in }L^\infty(\tau,T;L^\infty),
\qquad
\partial_ta_h\to F''(\phi)\phi_t
\quad\text{in }L^2(\tau,T;L^6).
\]
Passing to the limit in the time-integrated forms of
\eqref{diff-energy-one} and \eqref{diff-energy-two}, we obtain
\eqref{limitenergy1} and \eqref{limitenergy2} for almost every
pair of endpoints.

\section*{Statements and Declarations}

\subsection*{Funding}
Yinghua Li's work is supported by the National Natural Science Foundation of China (Grant No. 12371205), the Natural Science Foundation of Guangdong Province (Grant Nos. 2025A1515012026 and 2025A1515040001), and Key Laboratory of Mathematical Foundation and Computation in Nonlinear Sciences of Guangdong Higher Education Institutes, South China Normal University.
Jingxue Yin's work is supported by the National Natural Science Foundation of China (Grant No. 12171166), Jiangxi Provincial Natural Science Foundation (Grant No. 20243BCE51015), and the Natural Science Foundation of Guangdong Province (Grant No. 2025A1515012026).

\subsection*{Competing interests}
On behalf of all authors, the corresponding author states that there is no conflict of interest.

\subsection*{Data availability}
Data sharing is not applicable to this article as no datasets were generated or analysed during the current study.

\subsection*{Declaration of generative AI and AI-assisted technologies in the manuscript preparation process}

During the preparation of this work, the authors used ChatGPT 6.2 to improve the clarity and readability of the manuscript and to assist with the formatting of mathematical expressions. The author(s) reviewed and edited the output as needed and take full responsibility for the content of the published article.

\end{document}